\documentclass[11pt]{amsart}
\usepackage[utf8]{inputenc}
\usepackage[T1]{fontenc}
\usepackage{lmodern}
\usepackage[letterpaper,margin=1.2in]{geometry}
\usepackage{amsmath,amssymb,amsthm,mathtools}
\usepackage{enumitem}
\usepackage{tikz}
\usetikzlibrary{decorations.pathreplacing}
\usepackage[colorlinks=true,linkcolor=blue!45!black,citecolor=blue!45!black,urlcolor=blue!45!black]{hyperref}

\newtheorem{theorem}{Theorem}[section]
\newtheorem{lemma}[theorem]{Lemma}
\newtheorem{proposition}[theorem]{Proposition}
\newtheorem{corollary}[theorem]{Corollary}
\newtheorem{mainthm}{Theorem}

\theoremstyle{definition}
\newtheorem{definition}[theorem]{Definition}
\newtheorem{algorithm}[theorem]{Algorithm}
\newtheorem{example}[theorem]{Example}
\theoremstyle{remark}
\newtheorem{remark}[theorem]{Remark}
\numberwithin{equation}{section}

\newcommand{\K}{\mathbb{K}}
\newcommand{\F}{\mathbb{F}}
\newcommand{\Z}{\mathbb{Z}}
\newcommand{\N}{\mathbb{N}}
\newcommand{\Q}{\mathbb{Q}}
\newcommand{\R}{\mathbb{R}}
\newcommand{\OO}{\mathcal{O}}
\newcommand{\pp}{\mathfrak{p}}
\newcommand{\T}{\mathcal{T}}
\newcommand{\cA}{\mathcal{A}}
\newcommand{\cQ}{\mathcal{Q}}
\newcommand{\cS}{\mathcal{S}}

\newcommand{\SL}{\operatorname{SL}}
\newcommand{\PSL}{\operatorname{PSL}}
\newcommand{\PGL}{\operatorname{PGL}}

\newcommand{\Free}{\operatorname{Free}}
\newcommand{\Aut}{\operatorname{Aut}}
\newcommand{\Autp}{\operatorname{Aut}^{+}}
\newcommand{\Fix}{\operatorname{Fix}}
\newcommand{\Ax}{\operatorname{Ax}}
\newcommand{\tr}{\operatorname{tr}}
\newcommand{\chr}{\operatorname{char}}
\newcommand{\val}{v}
\newcommand{\bd}{\partial}
\newcommand{\lw}{\prec}
\newcommand{\lweq}{\preceq}
\newcommand{\gw}{\succ}
\newcommand{\gweq}{\succeq}
\newcommand{\pre}{\sqsubseteq}
\newcommand{\spre}{\sqsubset}
\newcommand{\Hh}{H}              
\newcommand{\Low}{L}             
\newcommand{\Bp}{B^{+}}          
\newcommand{\ce}{\varepsilon}    
\newcommand{\wh}[1]{\widehat{#1}}
\newcommand{\gen}[1]{\langle #1\rangle}
\newcommand{\pa}[1]{#1^{-}}      
\newcommand{\inv}{^{-1}}
\newcommand{\qq}{\mathfrak{q}}   

\begin{document}

\title[Discreteness of subgroups of $\SL_2$ over local fields]{Discreteness of subgroups of
$\SL_2(\K)$, $\K$ a non-Archimedean local field}

\author{Ari Markowitz}
\address{Department of Mathematics, University of Auckland, 38 Princes Street, 1010 Auckland, New Zealand}
\email{ari.markowitz@auckland.ac.nz}

\author{Jeroen Schillewaert}
\address{Department of Mathematics, University of Auckland, 38 Princes Street, 1010 Auckland, New Zealand}
\email{j.schillewaert@auckland.ac.nz}

\subjclass[2020]{Primary 20E08; Secondary 20G25, 20F10, 20E06, 22E40, 68W30}
\keywords{Discrete subgroups, non-Archimedean local fields, Bruhat--Tits tree, unipotent elements,
Nielsen reduction, free products, constructive membership problem}

\begin{abstract}
Let $k$ be a global field and $\K$ its completion at a non-Archimedean place.
We give an algorithm which decides whether a finitely generated subgroup of $\SL_2(k)$ is discrete in $\SL_2(\K)$ and solves the constructive membership problem for discrete subgroups.
In positive characteristic a discrete subgroup may contain unipotent elements of finite order.
For a group in which all torsion is unipotent, we give a Nielsen reduction on the Bruhat--Tits tree which either exhibits a certificate of indiscreteness or expresses the group as a free product of finite elementary abelian groups and a free group.
In the latter case the reduction gives a strict fundamental domain for the action on vertices and determines the stabilisers of the vertices of this domain.
A congruence construction reduces the general input to this case.
The proof uses the horoballs fixed by unipotent elements and a confluence criterion for reduction in the shortlex order.
\end{abstract}

\maketitle

\section{Introduction}\label{sec:intro}

Let $\K$ be a non-Archimedean local field, that is, a finite extension of $\Q_p$ or a field of formal Laurent series $\F_q((t))$.
The group $\SL_2(\K)$ acts on its Bruhat--Tits tree $\T_\K$, a $(q+1)$-regular tree where $q$ is the order of the residue field of $\K$, and a subgroup of $\SL_2(\K)$ is discrete if and only if the stabilisers of the vertices of $\T_\K$ in this subgroup are finite.
This paper is concerned with the following problem.

\begin{quote}
\emph{Given a finite subset $X$ of $\SL_2(\K)$, decide whether the group $\gen{X}$ is discrete.}
\end{quote}

Discrete subgroups of $\SL_2(\K)$ have been studied since the work of Ihara~\cite{Ihara}, who showed that the torsion-free ones are free;
see also \cite{Lubotzky,vdPV} and \cite[Chapter~II, \S1.5]{Serre}.
On the algorithmic side, Conder~\cite{Conder20} gave an algorithm deciding whether a given pair generates a discrete free subgroup of rank two in $\SL_2(\K)$, and Conder and the second author~\cite{CS} gave necessary and sufficient conditions for discreteness of two-generator subgroups of $\PSL_2(\K)$ when $\chr\K>0$, or when $\chr\K=0$ and either $\K=\Q_p$ or the residue characteristic is greater than~$5$.
A subgroup of $\SL_2(\K)$ is called \emph{non-elementary} if it stabilises no vertex, no end, and no pair of ends of $\T_\K$.
A non-elementary subgroup is discrete if and only if all its two-generator subgroups are discrete~\cite{CLS}, but this criterion involves infinitely many subgroups.
For an arbitrary finite number of generators of a group acting on a locally finite tree, Conder~\cite{Conder22} proposed an algorithm deciding whether the group is discrete and free, whose correctness depends on a conjecture which he proved for two and three generators.
The first author~\cite{Markowitz} then gave an unconditional algorithm which decides whether a finitely generated group of automorphisms of a tree acts freely on the geometric tree (equivalently, in the locally finite case, whether it is discrete and free).
This Nielsen reduction is related to Weidmann's theorem on groups acting on trees~\cite{Weidmann}.
For related algorithms over $\R$, see \cite{EKL,Gilman,KR,MarkowitzR}.

If $\chr\K=0$, Selberg's lemma provides a torsion-free subgroup of finite index in every finitely generated subgroup of $\SL_2(\K)$, and a torsion-free subgroup is discrete if and only if it acts freely on the vertices of $\T_\K$.
Hence the algorithm of~\cite{Markowitz}, applied to such a subgroup, solves the problem above in characteristic zero as soon as the subgroup can be computed;
for a finite subset $X$ of $\SL_2(k)$ with $k$ a number field this is done in Lemma~\ref{lem:selbergeff}.
In characteristic $p>0$ this breaks down:
a finitely generated subgroup of $\SL_2(\K)$ need not be virtually torsion-free, and a discrete subgroup may contain non-trivial \emph{unipotent} elements, which have order~$p$ and fix a horoball of $\T_\K$ pointwise.
What Selberg's lemma still gives is a subgroup of finite index in which every element of finite order is unipotent;
we say that such a group has \emph{unipotent torsion} (Definition~\ref{def:uniptorsion}, Lemma~\ref{lem:selberg}).
The purpose of this paper is to extend the reduction method of~\cite{Markowitz} to groups with unipotent torsion, and thereby to solve the problem above in all characteristics.

\begin{mainthm}\label{thm:A}
Let $k$ be a global field, let $v$ be a non-Archimedean place of $k$, and let $\K=k_v$ be the completion of $k$ at~$v$.
There is an algorithm which, given a finite subset $X$ of $\SL_2(k)$, decides whether $\gen{X}$ is a discrete subgroup of $\SL_2(\K)$.
\end{mainthm}

Every non-Archimedean local field is the completion of a global field at a non-Archimedean place.
The global field $k$ serves to provide exact arithmetic and reductions modulo places;
see Remark~\ref{rem:generality} for more general fields of coefficients.

The geometric reduction depends on an \emph{ordering} $(o,{<})$ of $\T_\K$: a base vertex $o$ together with a total order on the neighbours of each vertex $x$ such that, for $x\ne o$, the neighbour of $x$ towards $o$ is least (Definition~\ref{def:ordered}).

\begin{mainthm}\label{thm:B}
Let $\K$ be a non-Archimedean local field, let $(o,{<})$ be an ordering of the Bruhat--Tits tree $\T_\K$, and let $X$ be a finite subset of $\SL_2(\K)$ such that $G=\gen{X}$ has unipotent torsion.
Then every run of Algorithm~\textup{\ref{alg:main}} on $\K$, $(o,{<})$ and $X$ terminates and returns one of the following.
\begin{enumerate}[label=\textup{(\arabic*)}]
\item A certificate of indiscreteness for $G$, namely an elliptic element of $G$ of infinite order, or a non-trivial unipotent element $u\in G$ together with a hyperbolic element $h\in G$ such that $h$ fixes the fixed end of~$u$.
In this case $G$ is not discrete.
\item Finite subgroups $P_1,\dots,P_n$ of $G$ and a finite subset $F$ of $G$ such that the system $(P_1,\dots,P_n;F)$ is reduced with respect to $(o,{<})$ in the sense of Definition~\textup{\ref{def:reduced}} and $G$ is the free product of the subgroups $P_1,\dots,P_n$ and $\gen F$:
\[
  G \;=\; P_1*\dots*P_n*\gen{F} .
\]
In this case $G$ is discrete, every element of $F$ is hyperbolic, $\gen{F}$ is free on $F$, and for every $i$ the non-trivial elements of $P_i$ are unipotent and fix a common end of $\T_\K$.
If $\chr\K=p>0$, then every $P_i$ is an elementary abelian $p$-group; if $\chr\K=0$, then $n=0$.
Moreover, Theorem~\textup{\ref{thm:criterion}} gives a finite description of a strict fundamental domain for the action of $G$ on the set of vertices of~$\T_\K$ and of the stabiliser in $G$ of every vertex of this fundamental domain.
\end{enumerate}
If the elements of $X$ have entries in a subfield of $\K$ which is effective with respect to $(o,{<})$ in the sense of Definition~\textup{\ref{def:effective}}, then all steps of Algorithm~\textup{\ref{alg:main}} can be carried out effectively.
\end{mainthm}

Finally, the fundamental domain produced by the algorithm solves the constructive membership problem (Corollary~\ref{cor:membership}).
For subgroups of $\SL_2(\K)$ generated by a finite subset of $\SL_2(k)$, the following theorem extends \cite[Theorem~C]{Markowitz} from the subgroups acting freely on the vertices of $\T_\K$ to all discrete subgroups.

\begin{mainthm}\label{thm:C}
Let $k$ be a global field, let $v$ be a non-Archimedean place of $k$, let $\K=k_v$, and let $X$ be a finite subset of $\SL_2(k)$ such that $G=\gen{X}$ is a discrete subgroup of $\SL_2(\K)$.
There is an algorithm which, given $g\in\SL_2(k)$, decides whether $g\in G$ and, if so, writes $g$ as a word in the elements of $X\cup X\inv$.
\end{mainthm}

Appendix~\ref{sec:direct} gives a second proof of Theorems~\ref{thm:A} and~\ref{thm:C}, by congruence reduction and the purely hyperbolic algorithm of~\cite{Markowitz}, from a criterion for discreteness in terms of elliptic and unipotent elements, obtained by standard methods.
In addition to the subgroup with unipotent torsion of Lemma~\ref{lem:selbergeff}, that proof requires Schreier generators of congruence kernels of this subgroup at places which are found by an unbounded search (Remark~\ref{rem:schreier});
Theorem~\ref{thm:B} avoids these and computes the free factors and a fundamental domain for the group with unipotent torsion itself.

The free product decomposition in Theorem~\ref{thm:B} is related to a theorem of Weidmann \cite[Theorem~7]{Weidmann}.
Weidmann considers a finite set $M$ of automorphisms of a tree, partitioned into sets $S_1,\dots,S_m$ and a set $H$, together with Nielsen-type moves which conjugate some $S_j$, or multiply some element of $H$ on either side, by elements of the subgroup generated by the rest of~$M$.
When each $\gen{S_i}$ fixes a vertex, his theorem asserts that either $\gen{M}$ is the free product of the subgroups $\gen{S_i}$ and the free group on $H$, or finitely many moves transform $M$ into a set exhibiting an explicit obstruction:
the points fixed by non-trivial elements of two of the subgroups $\gen{S_i}$ meet, an element of $H$ maps the points fixed by non-trivial elements of some $\gen{S_i}$ to a set meeting them, or an element of $H$ is elliptic.
In Theorem~\ref{thm:B} the subgroups $\gen{S_i}$ correspond to the subgroups $P_i$, which are called primaries in Section~\ref{sec:marked}, the set $H$ corresponds to the set $F$ of hyperbolic generators, and the moves \ref{M1} and \ref{M2} of Section~\ref{sec:marked} are modelled on Weidmann's moves.
Weidmann's proof chooses a set minimising a complexity among all sets obtained from $M$ by moves, and is not constructive.
Theorem~\ref{thm:B} replaces this minimisation by finitely many local tests, namely the conditions of Definitions~\ref{def:admissible} and~\ref{def:reduced}, which Algorithm~\ref{alg:main} enforces by finitely many moves.
Termination is proved by descent in a well-founded order, and we do not bound the number of moves.
In addition, Theorem~\ref{thm:B} provides a strict fundamental domain, the stabilisers of the vertices of this domain, and certificates of indiscreteness.

\subsection*{Outline of the method}
Let $G=\gen{X}$ have unipotent torsion, and order the vertices of $\T_\K$ first by distance from $o$ and then lexicographically along the geodesics from $o$ (Section~\ref{sec:order}).
The aim is a generating set such that repeatedly applying generators which make a vertex smaller leads from every vertex to the least vertex of its orbit.
These least vertices form a strict fundamental domain. Labelled confluence also shows that the stabiliser of each is generated by the letters fixing it (Proposition~\ref{prop:confluence}).

A hyperbolic element makes smaller exactly the vertices of a half-tree, cut off by an edge of its axis (Lemma~\ref{lem:hyperbolic}).
Suppose all generators are hyperbolic and no two are inverse.
If the half-trees for the generators and their inverses are pairwise disjoint, the condition above holds and the group is free (Theorem~\ref{thm:freecriterion}).
Otherwise a Nielsen move produces an elliptic element or decreases a well-founded complexity of the generators.
This is the algorithm of~\cite{Markowitz} (Section~\ref{sec:hyperbolic}).

A non-trivial unipotent element fixes a horoball pointwise (Lemma~\ref{lem:unipotent}), and the unipotent generators are collected into finite subgroups with distinct fixed ends.
The new difficulty is that such a horoball may contain the cut edge of a hyperbolic generator $a$.
Passing across this edge conjugates the corresponding finite subgroup by $a$, so the conjugates obtained in this way must also be used in the descent (Section~\ref{sec:marked}).
A finite search computes these conjugates and either finds a certificate of indiscreteness (Section~\ref{sec:certificates}), finds two of these subgroups which can be merged after conjugation, or shows that the horoballs of all these subgroups are pairwise disjoint.
Algorithm~\ref{alg:main} alternates this search with Nielsen moves until the condition above holds (Theorem~\ref{thm:criterion});
each move decreases a well-founded complexity, so the algorithm terminates.

\section{Preliminaries}\label{sec:prelim}

\subsection{Trees}\label{subsec:trees}
A \emph{tree} is a simplicial tree.
For a tree $\T$ we write $V(\T)$ for its set of vertices, $d$ for the path metric on $V(\T)$, and $\bd\T$ for its set of ends.
For $x,y\in V(\T)$ we write $[x,y]$ for the geodesic from $x$ to $y$, regarded as a sequence of vertices, and for $\xi\in\bd\T$ we write $[x,\xi)$ for the ray from $x$ to $\xi$.
We identify a subtree with its set of vertices.
If $C$ is a non-empty subtree and $x\in V(\T)$, then $\pi_C(x)$ denotes the vertex of $C$ closest to $x$;
it lies on $[x,y]$ for every $y\in C$.

An automorphism $g$ of $\T$ is \emph{type-preserving} if $d(x,gx)$ is even for every $x\in V(\T)$;
such an automorphism acts without inversions.
The type-preserving automorphisms form a subgroup $\Autp(\T)$ of the automorphism group $\Aut(\T)$.
An element $g\in\Autp(\T)$ is \emph{elliptic} if its fixed point set $\Fix(g)\subseteq V(\T)$ is non-empty, and \emph{hyperbolic} otherwise.

\begin{lemma}\label{lem:trees}
Let $\T$ be a tree and let $g,g'\in\Autp(\T)$.
\begin{enumerate}[label=\textup{(T\arabic*)}]
\item\label{T1} If $g$ is elliptic, then $\Fix(g)$ is a subtree and, for every $x\in V(\T)$, the midpoint of $[x,gx]$ is $\pi_{\Fix(g)}(x)$.
\item\label{T2} If $g$ is hyperbolic, then the \emph{translation length} $\ell(g)=\min_{x\in V(\T)}d(x,gx)$ of $g$ is a positive even integer, the \emph{axis} $\Ax(g)=\{x\in V(\T): d(x,gx)=\ell(g)\}$ of $g$ is a bi-infinite geodesic on which $g$ acts as a translation by $\ell(g)$, and $d(x,gx)=\ell(g)+2d(x,\Ax(g))$ for all $x\in V(\T)$.
The only ends of $\T$ fixed by $g$ are the two ends of $\Ax(g)$.
\item\label{T3} If $g$ and $g'$ are elliptic and $\Fix(g)\cap\Fix(g')=\emptyset$, then $gg'$ is hyperbolic.
\end{enumerate}
\end{lemma}

\begin{proof}
For \ref{T2} and \ref{T3} see \cite[Chapter~I, \S\S6.4--6.5]{Serre}.
For \ref{T1}, the geodesic between fixed vertices is fixed pointwise.
If $x$ is not fixed, the first edge from $z=\pi_{\Fix(g)}(x)$ towards $x$ is moved, so $[x,gx]=[x,z]\cup[z,gx]$.
\end{proof}

Let $\T$ be a tree, $\xi\in\bd\T$, and $x,y\in V(\T)$.
The rays $[x,\xi)$ and $[y,\xi)$ eventually coincide, and we put $\beta_\xi(x,y)=d(y,z)-d(x,z)$ for any vertex $z$ on both rays;
this does not depend on $z$.
A \emph{horoball centred at $\xi$} is a set of the form $\{x\in V(\T):\beta_\xi(x,x_0)\ge 0\}$ with $x_0\in V(\T)$.
A horoball $B$ centred at $\xi$ is a subtree, it contains the ray $[x,\xi)$ for each of its vertices $x$, and two horoballs with the same centre are nested.

\subsection{The Bruhat--Tits tree of \texorpdfstring{$\SL_2(\K)$}{SL2(K)}}\label{subsec:BT}
For a non-Archimedean local field $\K$ we denote by $\val$ its normalised valuation, by $\OO$ its valuation ring, by $\pp$ its maximal ideal, and by $q$ the order of the residue field $\OO/\pp$;
for $n\in\Z$ the fractional ideal $\pp^n$ is $\{x\in\K:\val(x)\ge n\}$.
We denote by $\T_\K$ the Bruhat--Tits tree of $\SL_2(\K)$ \cite[Chapter~II, \S1]{Serre}:
its vertices are the homothety classes $[\Lambda]$ of $\OO$-lattices $\Lambda\subset\K^2$, and it is a $(q+1)$-regular tree whose set of ends is identified, $\SL_2(\K)$-equivariantly, with the projective line $\mathbb{P}^1(\K)$ of lines of $\K^2$.
The group $\SL_2(\K)$ acts on $\T_\K$ by type-preserving automorphisms, with kernel $\{\pm1\}$, and the stabiliser in $\SL_2(\K)$ of a vertex is a compact open subgroup.
We call an element of $\SL_2(\K)$ elliptic or hyperbolic if the automorphism of $\T_\K$ that it induces has this property, and use the same notation for its fixed set, axis, and translation length.
An element $g\in\SL_2(\K)$ is hyperbolic if and only if $\val(\tr g)<0$, and then $\ell(g)=-2\val(\tr g)$ \cite[Proposition~II.3.15]{MorganShalen}.

It is often convenient to describe $\T_\K$ in terms of balls.
Let $e_1,e_2$ be the standard basis of $\K^2$, and for $x\in\K$ and $n\in\Z$ let $B(x;n)=x+\pp^n$.
Every lattice is homothetic to exactly one lattice of the form $\OO(xe_1+e_2)+\pp^ne_1$ with $n\in\Z$ and $x$ determined modulo $\pp^n$, so that
\begin{equation}\label{eq:balls}
   B(x;n)\longmapsto[\OO(xe_1+e_2)+\pp^ne_1]
\end{equation}
is a bijection from the set of balls of $\K$ onto $V(\T_\K)$.
Under this bijection two balls are adjacent if and only if one is a maximal proper sub-ball of the other;
the end $\K(xe_1+e_2)$, $x\in\K$, is the limit of the balls $B(x;n)$ as $n\to+\infty$, and the end $\infty=\K e_1$ is the limit of $B(0;n)$ as $n\to-\infty$.
With the usual identification of $\mathbb{P}^1(\K)$ with $\K\cup\{\infty\}$, the group $\SL_2(\K)$ acts on the ends by M\"obius transformations.
If $g=\bigl(\begin{smallmatrix}a&b\\c&d\end{smallmatrix}\bigr)\in\SL_2(\K)$, then $g\OO^2=\OO(ae_1+ce_2)+\OO(be_1+de_2)$, and an elementary column operation gives
\begin{equation}\label{eq:imageofo}
  g\,B(0;0)=\begin{cases} B\bigl(b/d;\,-2\val(d)\bigr)&\text{if }\val(d)\le\val(c),\\[2pt]
                          B\bigl(a/c;\,-2\val(c)\bigr)&\text{if }\val(c)<\val(d).\end{cases}
\end{equation}

\begin{lemma}\label{lem:discrete}
Let $\K$ be a non-Archimedean local field and let $G$ be a subgroup of $\SL_2(\K)$.
Then $G$ is discrete if and only if the stabiliser $G_x$ of some \textup{(}equivalently, of every\textup{)} vertex $x$ of $\T_\K$ is finite.
In particular, if $G$ contains an elliptic element of infinite order, then $G$ is not discrete, and a subgroup of finite index of $G$ is discrete if and only if $G$ is discrete.
\end{lemma}

\begin{proof}
This is \cite[Lemma~4.4.1]{Kato}.
The ambient stabiliser is compact and open.
A discrete subgroup is closed and meets it in a finite group.
Conversely, if $G_x$ is finite, an open neighbourhood of $1$ in the ambient stabiliser meets $G$ only in $1$.
For a subgroup $G'$ of finite index of $G$, $[G_x:G'_x]\le[G:G']$.
\end{proof}

\subsection{Unipotent elements}\label{subsec:unipotent}
An element $u$ of $\SL_2(\K)$ is \emph{unipotent} if $(u-1)^2=0$, equivalently, if $\tr u=2$;
thus the identity is unipotent.

\begin{lemma}\label{lem:unipotent}
Let $\K$ be a non-Archimedean local field and let $u,u'\in\SL_2(\K)$ be non-trivial unipotent elements.
\begin{enumerate}[label=\textup{(\roman*)}]
\item\label{uni:horoball} $u$ fixes exactly one end $\xi_u$ of $\T_\K$, and $\Fix(u)$ is a horoball centred at $\xi_u$.
\item\label{uni:same} For every end $\xi$ of $\T_\K$, the set $U_\xi$ consisting of $1$ and of the non-trivial unipotent elements $g$ of $\SL_2(\K)$ with $\xi_g=\xi$ is a subgroup of $\SL_2(\K)$ isomorphic to $(\K,+)$.
In particular, if $\xi_u=\xi_{u'}$ then $u$ and $u'$ commute, $uu'$ is unipotent, and one of the sets $\Fix(u)$, $\Fix(u')$ contains the other.
\item\label{uni:diff} If $\xi_u\ne\xi_{u'}$, then $\tr(uu')\ne 2$, and $u$ and $u'$ do not commute.
Moreover $uu'$ is hyperbolic if $\Fix(u)\cap\Fix(u')=\emptyset$, and elliptic otherwise.
\item\label{uni:order} If $\chr\K=p>0$ then $u$ has order $p$;
if $\chr\K=0$ then $u$ has infinite order.
\end{enumerate}
\end{lemma}

\begin{proof}
The ends fixed by $u$ are its eigenlines.
Conjugating $u$ by an element of $\SL_2(\K)$, we may suppose that its unique eigenline is $\K e_1=\infty$.
Then $u=u_x=\bigl(\begin{smallmatrix}1&x\\0&1\end{smallmatrix}\bigr)$ for some $x\ne0$.
On balls, $u_xB(y;n)=B(y+x;n)$ for all $y\in\K$ and $n\in\Z$.
Thus $u_x$ fixes precisely the balls with $n\le\val(x)$, a horoball since passing to the neighbour towards $\infty$ decreases $n$ by one.
The group $U_\infty$ consists of the matrices $u_x$, $x\in\K$, and $u_xu_y=u_{x+y}$.
This proves \ref{uni:horoball}, \ref{uni:same}, and~\ref{uni:order}.

If $\xi_u\ne\xi_{u'}$, conjugating by an element of $\SL_2(\K)$ which fixes $\K e_1$, we may suppose that the eigenline of $u'$ is $\K e_2$.
Then $u'=\bigl(\begin{smallmatrix}1&0\\y&1\end{smallmatrix}\bigr)$ for some $y\ne0$, so $\tr(uu')=2+xy\ne2$.
Commutativity would force $u'$ to preserve the unique eigenline of $u$.
The last assertion follows from~\ref{T3}.
\end{proof}

\subsection{Unipotent torsion}\label{subsec:selberg}

\begin{definition}\label{def:uniptorsion}
Let $\K$ be a non-Archimedean local field.
A subgroup $G$ of $\SL_2(\K)$ has \emph{unipotent torsion} if every element of finite order of $G$ is unipotent.
\end{definition}

Such a group acts faithfully on $\T_\K$, since the kernel of the ambient action is $\{\pm1\}$ and $-1$ is unipotent only when $-1=1$.
In characteristic zero the condition amounts to torsion-freeness, by Lemma~\ref{lem:unipotent}\ref{uni:order}.

\begin{lemma}\label{lem:selberg}
Let $\K$ be a non-Archimedean local field and let $G$ be a finitely generated subgroup of $\SL_2(\K)$.
Then $G$ has a normal subgroup of finite index which has unipotent torsion.
\end{lemma}

\begin{proof}
This is Selberg's lemma \cite{Alperin,Selberg} in characteristic zero and \cite[Corollary~4.8]{Wehrfritz} in positive characteristic.
\end{proof}

\begin{lemma}\label{lem:selbergeff}
Let $k$ be a global field, let $v$ be a non-Archimedean place of $k$, and let $\K=k_v$.
There is an algorithm which, given a finite subset $X$ of $\SL_2(k)$, computes a finite generating set and a finite set of coset representatives of a normal subgroup $G_0$ of finite index of $G=\gen X$ which has unipotent torsion;
the elements computed are given as words in the elements of $X\cup X\inv$.
\end{lemma}

\begin{proof}
We use the congruence homomorphism method of Detinko, Flannery, and O'Brien \cite{DF,DFO}.
Choose a non-Archimedean place $\qq$ of $k$ at which all entries of the elements of $X$ are integral.
Such places can be found by enumeration, since there are only finitely many poles.
Let $\varphi_\qq$ be the reduction homomorphism on $G$ at~$\qq$.
Every torsion element of $\ker\varphi_\qq$ has order a power of the residue characteristic by \cite[Proposition~3.2]{DF}, applied to the valuation ring at~$\qq$.
If $\chr k=p>0$, take $G_0=\ker\varphi_\qq$.
A matrix $g$ of $p$-power order is unipotent, since $g^{p^a}=1$ implies $(g-1)^{p^a}=0$.
If $\chr k=0$, take a second such place $\qq'$ of different residue characteristic.
The common kernel $G_0=\ker\varphi_\qq\cap\ker\varphi_{\qq'}$ is torsion-free.
In either case, enumerate the finite image of $G$ from the images of the elements of $X$, retaining one word for each element.
These words form a transversal, from which Schreier generators of $G_0$ are obtained as words in the elements of $X\cup X\inv$ \cite{HEO}.
\end{proof}

\section{Certificates of indiscreteness}\label{sec:certificates}

\begin{definition}\label{def:certificate}
Let $\K$ be a non-Archimedean local field and let $G$ be a subgroup of $\SL_2(\K)$.
A \emph{certificate of indiscreteness} for $G$ is one of the following:
\begin{enumerate}[label=\textup{(C\arabic*)}]
\item\label{C1} an elliptic element of $G$ of infinite order;
\item\label{C2} a pair $(u,h)$ consisting of a non-trivial unipotent element $u\in G$ and a hyperbolic element $h\in G$ with $h\xi_u=\xi_u$.
\end{enumerate}
\end{definition}

\begin{lemma}\label{lem:certificate}
Let $\K$ be a non-Archimedean local field and let $G$ be a subgroup of $\SL_2(\K)$ which has a certificate of indiscreteness.
Then $G$ is not discrete.
\end{lemma}

\begin{proof}
For \ref{C1} use Lemma~\ref{lem:discrete}.
In \ref{C2}, conjugating $G$ by an element of $\SL_2(\K)$, we may suppose that $\xi_u=\infty$, and we write $u=u_x$ as above.
The upper triangular matrix $h$ has diagonal entries $\lambda,\lambda^{-1}$ with $\val(\lambda)\ne0$, since $\val(\tr h)<0$.
Replacing $h$ by $h^{-1}$ if necessary, suppose $\val(\lambda)>0$.
Then $h^muh^{-m}=u_{\lambda^{2m}x}\to1$ as $m\to\infty$, through distinct elements of~$G$.
\end{proof}

\begin{lemma}\label{lem:C1}
Let $\K$ be a non-Archimedean local field and let $G$ be a subgroup of $\SL_2(\K)$ with unipotent torsion.
\begin{enumerate}[label=\textup{(\alph*)}]
\item\label{C1:rec} A non-trivial elliptic element $g\in G$ is a certificate of type \textup{\ref{C1}} for $G$ if and only if $\chr\K=0$ or $g$ is not unipotent.
\item\label{C1:prod} If $u,u'\in G$ are non-trivial unipotent elements such that $\xi_u\ne\xi_{u'}$ and $\Fix(u)\cap\Fix(u')\ne\emptyset$, then $uu'$ is a certificate of type \textup{\ref{C1}} for $G$.
\end{enumerate}
\end{lemma}

\begin{proof}
Part~\ref{C1:rec} follows from the torsion hypothesis and Lemma~\ref{lem:unipotent}\ref{uni:order}.
In~\ref{C1:prod}, $uu'$ is elliptic with trace different from $2$ by Lemma~\ref{lem:unipotent}\ref{uni:diff}.
\end{proof}

\section{Ordered trees, the shortlex order and lowering sets}\label{sec:order}

\subsection{Ordered trees}\label{subsec:theorder}

\begin{definition}\label{def:ordered}
An \emph{ordered tree} is a triple $(\T,o,{<})$ consisting of a locally finite tree $\T$, a vertex $o\in V(\T)$, called the \emph{base vertex}, and a family ${<}=(<_x)_{x\in V(\T)}$ in which $<_x$ is a total order on the set of neighbours of $x$ such that, if $x\ne o$, the neighbour of $x$ on $[x,o]$ is the least element.
If $\K$ is a non-Archimedean local field and $(\T_\K,o,{<})$ is an ordered tree, we call $(o,{<})$ an \emph{ordering} of $\T_\K$ and $(\T_\K,o,{<})$ an \emph{ordered Bruhat--Tits tree}.
\end{definition}

Let $(\T,o,{<})$ be an ordered tree.
For $x\in V(\T)\setminus\{o\}$ the \emph{parent} $\pa{x}$ of $x$ is the neighbour of $x$ on $[x,o]$;
the other neighbours of $x$ are its \emph{children}, and all neighbours of $o$ are children of~$o$.
For $x,w\in V(\T)$ we write $x\pre w$ if $x\in[o,w]$, and $x\spre w$ if moreover $x\neq w$, and we put
\[
  \Hh(x)=\{w\in V(\T): x\pre w\},
\]
the \emph{half-tree} hanging at $x$.
For $g\in\Autp(\T)$ we put $|g|=d(o,go)$, an even integer.
These notions, and those introduced in the following definitions, depend on the ordered tree $(\T,o,{<})$.

\begin{definition}\label{def:shortlex}
Let $(\T,o,{<})$ be an ordered tree.
For distinct $w,w'\in V(\T)$ we write $w\lw w'$ if either $d(o,w)<d(o,w')$, or $d(o,w)=d(o,w')$ and $y<_m y'$, where $m$ is the last common vertex of $[o,w]$ and $[o,w']$ and $y$, $y'$ are the vertices following $m$ on $[o,w]$ and $[o,w']$ respectively.
We call $\lw$ the \emph{shortlex order} of $(\T,o,{<})$.
\end{definition}

This is the order of \cite[Definition~2.16]{Markowitz} on the paths $[o,w]$.
Each sphere about $o$ is finite, so $\lw$ is a well-order.
The least vertex of a non-empty subtree $C$ is $\pi_C(o)$.

\subsection{Lowering sets}

\begin{definition}\label{def:lowering}
Let $(\T,o,{<})$ be an ordered tree with shortlex order $\lw$, and let $g\in\Autp(\T)$.
We say that $g$ \emph{lowers} a vertex $w$ if $gw\lw w$, and we put $\Low(g)=\{w\in V(\T): gw\lw w\}$.
A \emph{root} of $g$ is a vertex $r\in\Low(g)$ whose parent does not belong to $\Low(g)$;
the set of roots of $g$ is denoted by $\rho(g)$.
For a subset $\cA$ of $\Autp(\T)$, a vertex is \emph{$\cA$-minimal} if it is not lowered by any element of $\cA$, and $D(\cA)$ denotes the set of $\cA$-minimal vertices.
\end{definition}

Note that $o\notin\Low(g)$, so that every element of $\Low(g)$ has a parent.

\begin{lemma}\label{lem:monotone}
Let $(\T,o,{<})$ be an ordered tree and let $g\in\Autp(\T)$.
\begin{enumerate}[label=\textup{(\alph*)}]
\item\label{mon:a} If $x\in\Low(g)$, then $\Hh(x)\subseteq\Low(g)$.
\item\label{mon:b} $\Low(g)$ is the disjoint union of the half-trees $\Hh(r)$, $r\in\rho(g)$.
\item\label{mon:c} For every subset $\cA$ of $\Autp(\T)$, the set $D(\cA)$ is a subtree containing~$o$.
\end{enumerate}
\end{lemma}

\begin{proof}
If $gx\lw x$ and $x\pre w$, then
\[
  d(o,gw)\le d(o,gx)+d(x,w)\le d(o,x)+d(x,w)=d(o,w).
\]
In case of equality, $[o,gw]$ extends $[o,gx]$ and $[o,w]$ extends $[o,x]$.
The first differing edges thus give $gw\lw w$.
This proves~\ref{mon:a}.
For every lowered vertex $w$, the first lowered vertex on $[o,w]$ is the unique root on this path, proving~\ref{mon:b}.
The complement of any union of the half-trees in~\ref{mon:b} contains the path from $o$ to each of its vertices, giving~\ref{mon:c}.
\end{proof}

\begin{lemma}\label{lem:elliptic}
Let $(\T,o,{<})$ be an ordered tree and let $e\in\Autp(\T)$ be elliptic.
Then
\[
  \rho(e)=\{\,r\in V(\T)\setminus(\Fix(e)\cup\{o\}): \pa{r}\in\Fix(e)\ \text{and}\ er<_{\pa r} r\,\}.
\]
Consequently, if $w\in V(\T)\setminus\Fix(e)$, $z=\pi_{\Fix(e)}(w)$, and $\gamma$ is the neighbour of $z$ on $[z,w]$, then $e$ lowers $w$ if and only if $e\gamma<_z\gamma$.
In this case $\gamma$ is a child of $z$ and a root of $e$, so that $z\in[o,w]$;
moreover $d(o,ew)<d(o,w)$ if $e\gamma$ is the parent of $z$, and $d(o,ew)=d(o,w)$ otherwise.
\end{lemma}

\begin{proof}
Since $z$ is fixed and $\gamma$ is moved, $w$ and $ew$ lie in distinct components of $\T\setminus\{z\}$, indexed by $\gamma$ and $e\gamma$.
If $\gamma$ is the parent of $z$, then $d(o,w)<d(o,z)+d(z,w)=d(o,ew)$;
if $e\gamma$ is the parent, the reverse inequality holds.
In all other cases both paths from $o$ pass through $z$ and their next edges give the comparison.
Thus $ew\lw w$ exactly when $e\gamma<_z\gamma$.
In that case $\gamma\pre w$, $e$ lowers $\gamma$, and $e$ fixes its parent $z$.
Lemma~\ref{lem:monotone} now gives the formula for $\rho(e)$.
\end{proof}

\begin{lemma}\label{lem:hyperbolic}
Let $(\T,o,{<})$ be an ordered tree and let $f\in\Autp(\T)$ be hyperbolic.
Put $h=|f|/2$, and let $(p_0,\dots,p_{2h})=[o,fo]$ and $(q_0,\dots,q_{2h})=[o,f\inv o]$.
Then $p_h\ne q_h$ and $f(q_i)=p_{2h-i}$ for all $i$.
Define
\[
  (r_f,\,r_{f\inv})=\begin{cases}(q_h,\;p_{h+1}) &\text{if } p_h\lw q_h,\\ (q_{h+1},\;p_h)&\text{if }q_h\lw p_h.\end{cases}
\]
\begin{enumerate}[label=\textup{(\roman*)}]
\item\label{hyp:root} $\Low(f)=\Hh(r_f)$ and $\Low(f\inv)=\Hh(r_{f\inv})$;
these half-trees are disjoint.
Thus $r_f$ is the unique root of~$f$.
\item\label{hyp:pair} $f(r_f)=\pa{r_{f\inv}}$ and $f(\pa{r_f})=r_{f\inv}$;
in particular $f\Hh(r_f)=V(\T)\setminus\Hh(r_{f\inv})$.
\item\label{hyp:tie} Let $w\in\Low(f)$.
Then $d(o,fw)\le d(o,w)$.
If $d(o,fw)=d(o,w)$, then $p_h\lw q_h$, $\pi_{\Ax(f)}(w)=r_f$, and the geodesics $[o,w]$ and $[o,fw]$ have exactly the first $h-\ell(f)/2$ edges in common.
\end{enumerate}
\end{lemma}

\begin{proof}
Put $x_0=\pi_{\Ax(f)}(o)$ and $d_0=d(o,x_0)=h-\ell(f)/2$.
Number the vertices of $\Ax(f)$ so that $fx_i=x_{i+\ell(f)}$.
The two geodesics $[o,f^{\pm1}o]$ pass through $x_0$ and then along opposite sides of the axis, so $p_h=x_{\ell(f)/2}$, $q_h=x_{-\ell(f)/2}$.
Reversing $f[o,f\inv o]$ gives $f(q_i)=p_{2h-i}$.

For $w\in V(\T)$ let $q_j$ be the last common vertex of $[o,w]$ and $[o,f\inv o]$.
Since $q_j$ is the projection of $w$ onto $[o,f\inv o]$, it lies on both $[o,w]$ and $[f\inv o,w]$, hence
\[
  d(o,fw)-d(o,w)=d(f\inv o,w)-d(o,w)=\bigl(2h-j+d(q_j,w)\bigr)-\bigl(j+d(q_j,w)\bigr)=2(h-j).
\]
If $j=h$, then $w$ projects to $q_h$ on the axis and $fw$ projects to $p_h$:
both neighbours of $q_h$ on the axis lie on $[o,f\inv o]$.
Hence the two paths from $o$ separate at $x_0$, with $fw\lw w$ precisely when $p_h\lw q_h$.
Thus $\Low(f)=\Hh(q_h)$ if $p_h\lw q_h$, and $\Low(f)=\Hh(q_{h+1})$ otherwise.
Applying this to $f\inv$ gives the stated disjoint half-trees and proves~\ref{hyp:root} and~\ref{hyp:tie}.
The formula for $f(q_i)$ shows that $f$ maps $\{\pa{r_f},r_f\}$ to $\{r_{f\inv},\pa{r_{f\inv}}\}$ in the indicated order;
the corresponding components are exchanged as in~\ref{hyp:pair}.
\end{proof}

\begin{definition}\label{def:cut}
Let $(\T,o,{<})$ be an ordered tree and let $f\in\Autp(\T)$ be hyperbolic.
The vertex $r_f$ of Lemma~\ref{lem:hyperbolic} is called the \emph{root} of $f$, the edge $\ce_f=\{\pa{r_f},r_f\}$ of $\Ax(f)$ is the \emph{cut edge} of $f$, and the segment $U(f)=[\pa{r_f},\pa{r_{f\inv}}]$ of $\Ax(f)$ is the \emph{fundamental interval} of $f$;
thus $U(f)=U(f\inv)$.
\end{definition}

\begin{figure}[ht]
\centering
\begin{tikzpicture}[x=0.92cm,y=0.92cm, every node/.style={font=\small}]
  \draw (-6.6,0) -- (6.6,0);
  \foreach \i in {-6,...,6} \fill (\i,0) circle (1.5pt);
  \draw[very thick] (-4,0) -- (-3,0);
  \draw[very thick] (2,0) -- (3,0);
  \draw[densely dashed] (0,0) -- (0,1.15);
  \fill (0,1.15) circle (1.5pt) node[above] {$o$};
  \node[below] at (0,-0.05) {$x_0$};
  \node[above] at (-4,0.05) {$r_f$};
  \node[above] at (-3,0.02) {$\pa{r_f}$};
  \node[above] at (2,0.02) {$\pa{r_{f\inv}}$};
  \node[above] at (3.1,0.05) {$r_{f\inv}$};
  \draw[decorate,decoration={brace,mirror,amplitude=5pt}] (-3,-0.8) -- (2,-0.8)
        node[midway,below=6pt] {$U(f)$};
  \draw[->] (-4,-0.8) -- (-6.5,-0.8) node[midway,below] {$\Low(f)=\Hh(r_f)$};
  \draw[->] (3,-0.8) -- (6.5,-0.8) node[midway,below] {$\Low(f\inv)=\Hh(r_{f\inv})$};
  \draw[->] (4.6,0.75) -- (5.8,0.75) node[midway,above] {$f$};
\end{tikzpicture}
\caption{The axis of a hyperbolic element $f$ with $\ell(f)=6$:
roots, cut edges (thick), and the fundamental interval.}\label{fig:cut}
\end{figure}
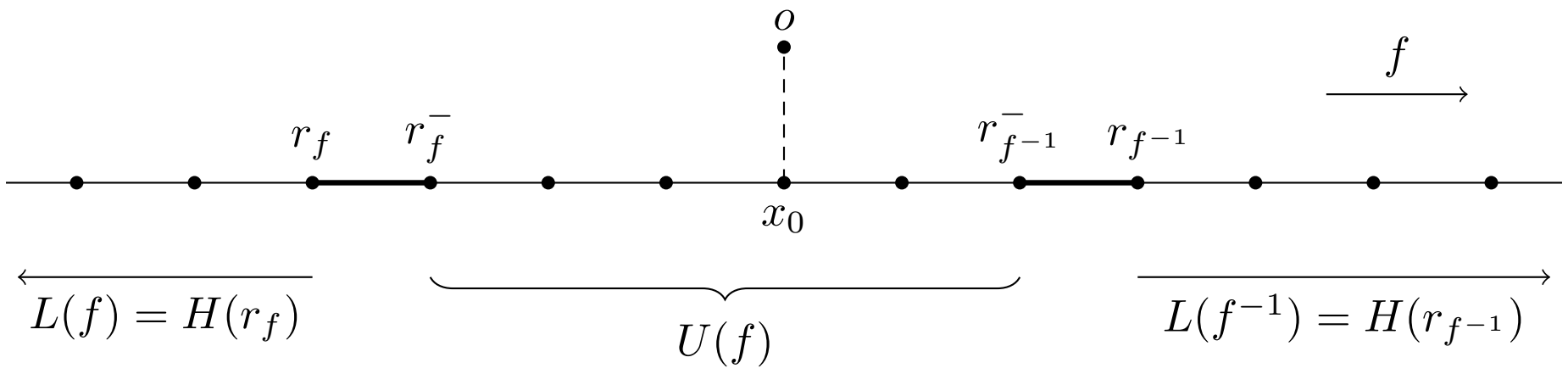

The segment $U(f)$ consists of the $\ell(f)$ vertices of the half-open interval of \cite[\S4]{Markowitz} centred at $\pi_{\Ax(f)}(o)$;
it contains the smaller of its two possible endpoints.
The cut edges $\ce_f$ and $\ce_{f\inv}=f\ce_f$ bound this interval, whence
\begin{equation}\label{eq:fundint}
 V(\T)\setminus\bigl(\Hh(r_f)\cup\Hh(r_{f\inv})\bigr)
 =\{w\in V(\T):\pi_{\Ax(f)}(w)\in U(f)\}.
\end{equation}
See Figure~\ref{fig:cut}.

\subsection{Label sequences and effectivity}\label{subsec:effective}

\begin{definition}\label{def:effective}
Let $(\T,o,{<})$ be an ordered tree.
The \emph{label sequence} of a vertex $w$ with $[o,w]=(w_0,\dots,w_m)$ is the sequence $\lambda(w)=(\lambda_1,\dots,\lambda_m)$ of positive integers in which $\lambda_i$ is the number of neighbours $y$ of $w_{i-1}$ with $y\le_{w_{i-1}}w_i$.
A subgroup $\Delta$ of $\Autp(\T)$ is \emph{effective} with respect to $(\T,o,{<})$ if the elements of $\Delta$ are encoded by finite strings in such a way that products and inverses in $\Delta$, equality of elements of $\Delta$, and the map $g\mapsto\lambda(go)$ on $\Delta$ are computable.

If $(\T_\K,o,{<})$ is an ordered Bruhat--Tits tree, a subfield $k$ of $\K$ is \emph{effective} with respect to $(o,{<})$ if the elements of $k$ are encoded by finite strings in such a way that the field operations of $k$, equality of elements of $k$, and the map $\SL_2(k)\to\bigcup_m\N^m$, $g\mapsto\lambda(go)$, are computable.
In this case the image of $\SL_2(k)$ in $\Autp(\T_\K)$ is effective with respect to $(\T_\K,o,{<})$.
\end{definition}

The map $w\mapsto\lambda(w)$ identifies the vertex order with shortlex on its image.

\begin{lemma}\label{lem:effective}
Let $(\T,o,{<})$ be an ordered tree and let $\Delta$ be a subgroup of $\Autp(\T)$ which is effective with respect to $(\T,o,{<})$.
For $g\in\Delta$ and $0\le i\le|g|$ let $[o,go]_i$ denote the $i$-th vertex of the geodesic $[o,go]$, so that $[o,go]_0=o$.
Given $g,g'\in\Delta$ and $i$, one can compute
\begin{enumerate}[label=\textup{(\alph*)}]
\item the label sequences of the vertices $[o,go]_i$ and $g'\,[o,go]_i$;
\item whether $g$ is elliptic or hyperbolic;
\item if $g$ is hyperbolic, the translation length $\ell(g)$ and the label sequences of the roots $r_g$, $r_{g\inv}$ and of the vertices $\pa{r_g}$, $\pa{r_{g\inv}}$;
\item if $g$ is elliptic, the label sequence of $\pi_{\Fix(g)}(o)$.
\end{enumerate}
\end{lemma}

\begin{proof}
The labels of the vertices on $[o,go]$ are the successive prefixes of $\lambda(go)$.
The path $g'[o,go]=[g'o,g'go]$ is obtained by going backwards along the labels of $g'o$ to their longest common prefix with the labels of $g'go$, then forwards to $g'go$.
This proves (a).
By~\ref{T1} an elliptic $g$ satisfies $|g^2|\le |g|$ and $\pi_{\Fix(g)}(o)=[o,go]_{|g|/2}$.
By~\ref{T2} a hyperbolic $g$ satisfies $|g^2|-|g|=\ell(g)>0$;
the roots of $g$ and of $g\inv$ and the parents of these roots are given by Lemma~\ref{lem:hyperbolic}.
\end{proof}

For Bruhat--Tits trees, effective subfields are provided by global fields and the following orderings.

\begin{definition}\label{def:standard}
Let $\K$ be a non-Archimedean local field, let $\varpi$ be a uniformiser of $\K$, let $R\subset\OO$ be a set of representatives of the residue field $\OO/\pp$ with $0\in R$, and let $\leqslant$ be a total order on $R$.
Every $x\in\K$ has a unique expansion $x=\sum_{i\ge i_0}c_i(x)\varpi^i$ with $c_i(x)\in R$.
If $B'$ is a maximal proper sub-ball of a ball $B(x;n)$, the element $c_n(y)\in R$ is the same for all $y\in B'$;
we call it the \emph{digit} of $B'$.
The \emph{standard ordering} of $\T_\K$ associated with $(\varpi,R,\leqslant)$ is the ordering $(o,{<})$ which, in terms of the bijection~\eqref{eq:balls}, is given as follows:
$o=B(0;0)$, and among the neighbours of a ball $B=B(x;n)$ the parent of $B$ comes first \textup{(}if $B\ne o$\textup{)}, followed by the ball $B(x;n-1)$ if it is not the parent, followed by the remaining maximal proper sub-balls of $B$ in increasing order of their digits.
\end{definition}

\begin{lemma}\label{lem:global}
Let $k$ be a global field, let $v$ be a non-Archimedean place of $k$, and let $\K=k_v$.
Let $\varpi\in k$ be a uniformiser of $\K$, let $R\subset k\cap\OO$ be a set of representatives of $\OO/\pp$ with $0\in R$, and let $\leqslant$ be a total order on $R$.
Then $k$, with the usual encoding of the elements of a global field, is effective with respect to the standard ordering of $\T_\K$ associated with $(\varpi,R,\leqslant)$.
\end{lemma}

\begin{proof}
The valuation, residue map, and field operations in a global field with a specified place are computable in its usual representation;
see \cite[Chapter~4]{Cohen} for number fields and \cite[\S\S2,4--5]{GMN} for global fields.
The digits of $y\in k$ are obtained by taking residues and subtracting the corresponding multiples of $\varpi^i$ successively, starting at $i=\val(y)$ for $y\ne0$.
By~\eqref{eq:imageofo} one computes $go=B(y;n)$ over $k$.
Put $m=\min\{0,n,\val(y)\}$, with $\val(0)=+\infty$.
The path from $o$ first ascends through the balls $B(0;j)$ to $B(0;m)$ and then descends through $B(y;m+1),\ldots,B(y;n)$.
Its labels follow from the stated ordering and the digits of $y$.
Such $\varpi$ and $R$ exist since $k$ is dense in $\K$.
\end{proof}

\section{A confluence criterion}\label{sec:confluence}

We use the following labelled form of the confluence criterion of Newman~\cite{Newman}.

\begin{definition}\label{def:descent}
A \emph{descent system} $(G,V,\lw,\cA,\wh G,\pi,\iota)$ consists of a group $G$ acting on a set $V$, a well-ordering $\lw$ of $V$, a generating set $\cA$ of $G$ with $\cA=\cA\inv$, a group $\wh G$ with a homomorphism $\pi\colon\wh G\to G$, and a map $\iota\colon\cA\to\wh G$, written $a\mapsto\wh a$, such that $\pi(\wh a)=a$ and $\wh{a\inv}=\wh a\inv$ for all $a\in\cA$ and such that the elements $\wh a$, $a\in\cA$, generate $\wh G$.
Given such a system, we use the following terminology.
\begin{itemize}
\item An element $w\in V$ is \emph{$\cA$-minimal} if $aw\gweq w$ for all $a\in\cA$;
the set of $\cA$-minimal elements is denoted by $D(\cA)$.
\item A \emph{path} from $w_0\in V$ is a finite sequence $a_1,\dots,a_r$ of elements of $\cA$, possibly empty.
The \emph{vertices} of the path are the elements $w_j=a_j\cdots a_1w_0$, $0\le j\le r$, the \emph{endpoint} of the path is $w_r$, and the \emph{label} of the path is $\wh a_r\cdots\wh a_1\in\wh G$.
The \emph{reverse} of the path is the path $a_r\inv,\dots,a_1\inv$ from $w_r$; the endpoint of the reverse is $w_0$ and the label of the reverse is the inverse of the label of the path.
\item A \emph{descent} from $w_0\in V$ is a path from $w_0$ whose vertices satisfy $w_0\gw w_1\gw\dots\gw w_r$.
\item For $w\in V$, $S(w)$ is the subgroup of $\wh G$ generated by the elements $\wh s$ with $s\in\cA$ and $sw=w$.
\end{itemize}
The descent system is \emph{locally confluent} if the following two conditions hold.
\begin{enumerate}[label=\textup{(\Alph*)},leftmargin=3.2em]
\item[\textup{(LC)}] For all $w\in V$ and $a,b\in\cA$ with $aw\lw w$ and $bw\lw w$ there are a descent from $aw$ with label $\alpha$ and a descent from $bw$ with label $\beta$ which have the same endpoint $w'$, and an element $\sigma\in S(w')$, such that $\sigma\alpha\wh a=\beta\wh b$.
\item[\textup{(ST)}] For all $w\in V$ and $a,s\in\cA$ with $aw\lw w$ and $sw=w$ there are a descent from $aw$ with label $\alpha$ and endpoint $w'$, and an element $\sigma\in S(w')$, such that $\alpha\wh a\wh s=\sigma\alpha\wh a$.
\end{enumerate}
\end{definition}

\begin{proposition}\label{prop:confluence}
Let $(G,V,\lw,\cA,\wh G,\pi,\iota)$ be a locally confluent descent system.
Then:
\begin{enumerate}[label=\textup{(\arabic*)}]
\item every $G$-orbit in $V$ contains exactly one element of $D(\cA)$, namely the least element of the orbit;
\item for $w_0\in D(\cA)$, the stabiliser of $w_0$ in $\wh G$ \textup{(}acting through $\pi$\textup{)} is $S(w_0)$;
consequently the stabiliser of $w_0$ in $G$ is generated by the elements of $\cA$ fixing $w_0$, and $\ker\pi\le S(w_0)$;
\item if $\pi$ is injective on $S(w_0)$ for some $w_0\in D(\cA)$, then $\pi$ is an isomorphism.
\end{enumerate}
\end{proposition}

\begin{proof}
We apply a peak-reduction argument, as in Whitehead's method for automorphisms of free groups \cite{HigginsLyndon,McCool}.
Consider a path from an $\cA$-minimal element $w_0$ whose endpoint is $\cA$-minimal.
We show that there is a path from $w_0$ with the same endpoint and the same label all of whose vertices are equal to $w_0$.
We induct on the multiset of the vertices of the path, ordered by the well-founded multiset extension of $\lw$~\cite{DershowitzManna}.

If the vertices of the path are not all equal, the largest vertex $w$ of the path exceeds both $w_0$ and the endpoint:
a path from an $\cA$-minimal element can leave this element only by an ascent, and the same applies to the reverse of the path.
Choose a maximal run of consecutive occurrences of $w$ among the vertices of the path.
If the run has length one, the vertices of the path before and after this occurrence of $w$ are $aw$ and $bw$ for some $a,b\in\cA$ with $aw,bw\lw w$, the two letters of the path at this place being $a\inv$ and $b$.
By \textup{(LC)} replace these two letters by the descent labelled $\alpha$, a path of letters fixing the common endpoint $w'$ whose label is $\sigma$, and the reverse of the descent labelled $\beta$.
The label of the new piece is $\beta\inv\sigma\alpha=\wh b\wh a\inv$, the label of the two letters replaced.
If the run has length at least two, let $s$ be the last letter of the path which leads from $w$ to $w$ within this run, and let $a$ be the following letter, by which the path leaves $w$.
By \textup{(ST)} replace the two letters $s,a$ by the letter $a$, the descent labelled $\alpha$, a path of letters fixing the endpoint $w'$ of this descent whose label is $\sigma$, and the reverse of the descent.
The label of the new piece is $\alpha\inv\sigma\alpha\wh a=\wh a\wh s$.
In each replacement one occurrence of $w$ disappears and every inserted vertex is smaller than $w$, proving the assertion.

The least element of each orbit is $\cA$-minimal.
By the assertion, a path from an $\cA$-minimal element $w_0$ whose endpoint is $\cA$-minimal has endpoint $w_0$, and the label of the path lies in $S(w_0)$.
Conversely $S(w_0)$ fixes $w_0$.
Since the elements $\wh a$, $a\in\cA$, generate $\wh G$, this proves (1) and (2);
(3) follows from $\ker\pi\le S(w_0)$ and the surjectivity of $\pi$.
\end{proof}

\section{The purely hyperbolic case}\label{sec:hyperbolic}

For a subset $F$ of a group we put $F^\pm=F\cup F\inv$.

\begin{definition}\label{def:reducedhyp}
Let $(\T,o,{<})$ be an ordered tree.
A finite subset $F$ of $\Autp(\T)$ is \emph{reduced} with respect to $(\T,o,{<})$ if all elements of $F$ are hyperbolic, $F\cap F\inv=\emptyset$, and the roots $r_a$, $a\in F^\pm$, are pairwise incomparable with respect to $\pre$.
\end{definition}

The last condition says that the half-trees $\Low(a)=\Hh(r_a)$, $a\in F^\pm$, are pairwise disjoint, or equivalently that no $a\in F^\pm$ lowers the root of another element of $F^\pm$.

\begin{theorem}\label{thm:freecriterion}
Let $(\T,o,{<})$ be an ordered tree and let $F\subset\Autp(\T)$ be a finite set which is reduced with respect to $(\T,o,{<})$.
Then $\gen F$ is free with basis $F$ and acts freely on $V(\T)$, and
\[
  D(F^\pm)=V(\T)\setminus\bigcup_{a\in F^\pm}\Hh(r_a) =\{w\in V(\T):\pi_{\Ax(f)}(w)\in U(f)\ \text{for all } f\in F\}
\]
contains exactly one vertex of every $\gen F$-orbit.
\end{theorem}

\begin{proof}
Apply Proposition~\ref{prop:confluence} to the free group on $F$ mapping onto $\gen F$, with alphabet $F^\pm$.
The half-trees $\Low(a)$ are disjoint, so every vertex is lowered by at most one letter.
Thus \textup{(LC)} holds with empty descents.
No letter fixes a vertex, so \textup{(ST)} is vacuous and every $S(w)$ is trivial.
The asserted description of the fundamental domain follows from~\eqref{eq:fundint}.
\end{proof}

\begin{definition}\label{def:kappa}
Let $(\T,o,{<})$ be an ordered tree and let $f\in\Autp(\T)$ be hyperbolic.
Let $\rho_1(f)\lw\rho_2(f)$ be the two roots $r_f$, $r_{f\inv}$ in increasing order.
The \emph{complexity} of $f$ is
\[
  \kappa(f)=\bigl(|f|,\rho_1(f),\rho_2(f)\bigr)\in\N\times V(\T)\times V(\T) .
\]
The set $\N\times V(\T)\times V(\T)$ is ordered lexicographically;
this is a well-ordering.
\end{definition}

Thus $\kappa(f)=\kappa(f\inv)$.
Unlike the order of \cite[Definition~2.18]{Markowitz}, this complexity also records the successor of the smaller midpoint, as required for an elliptic replacement in Lemma~\ref{lem:Emove}.

\begin{lemma}\label{lem:kappa}
Let $(\T,o,{<})$ be an ordered tree, and let $f,f'\in\Autp(\T)$ be hyperbolic with $|f|=|f'|=2h$.
Let $(p_i),(q_i)$ and $(p_i'),(q_i')$ be the geodesics from $o$ to $fo,f\inv o$ and to $f'o,f'^{-1}o$ respectively, and suppose that $p'_h=p_h$.
\begin{enumerate}[label=\textup{(\alph*)}]
\item If $q'_h\lw q_h$, then $\kappa(f')<\kappa(f)$.
\item If $q'_h=q_h\lw p_h$ and $q'_{h+1}\lw q_{h+1}$, then $\kappa(f')<\kappa(f)$.
\end{enumerate}
\end{lemma}

\begin{proof}
The first root in shortlex is $\max\{p_h,q_h\}$;
the second is the successor of the smaller midpoint along its geodesic.
In (a), decreasing $q_h$ either decreases the maximum or leaves $p_h$ as maximum and decreases the successor of the smaller midpoint.
In (b), only the latter comparison is needed.
\end{proof}

\begin{lemma}\label{lem:Hmove}
Let $(\T,o,{<})$ be an ordered tree, and let $f,g\in\Autp(\T)$ be hyperbolic elements such that $g$ lowers the root $r_f$ of $f$, that is, $r_g\pre r_f$.
\begin{enumerate}[label=\textup{(\roman*)}]
\item If $r_g\ne r_f$ or $|g|\le|f|$, then $f'=fg\inv$ satisfies $|f'|\le|f|$, and if $f'$ is hyperbolic then $\kappa(f')<\kappa(f)$.
\item If $r_g=r_f$ and $|g|>|f|$, then $|gf\inv|<|g|$.
\end{enumerate}
\end{lemma}

\begin{proof}
Write $|f|=2h$, $y=f\inv o$, and $f'=fg\inv$.
Use $(p_i),(q_i)$ for the paths associated with $f$ as in Lemma~\ref{lem:hyperbolic}, and primes for those associated with $f'$.
Since $r_g\pre r_f\pre y$, we have $gy\lw y$ and $|f'|\le |f|$.

(i) Assume $|f'|=|f|$ and $f'$ hyperbolic.
By Lemma~\ref{lem:hyperbolic}\ref{hyp:tie}, $y$ projects to $r_g$ on $\Ax(g)$, and $[o,gy]$ precedes $[o,y]$ lexicographically, diverging strictly before depth $d(o,r_g)=|g|/2$.
Both $[y,o]$ and $[y,g\inv o]$ start with $[y,r_g]$, since the projections of $o$ and $g\inv o$ to $\Ax(g)$ are distinct from $r_g$.
The depth of $r_g$ is at most $h$:
either it is a proper ancestor of $r_f$, whose depth is at most $h+1$, or $|g|\le|f|$.
Hence $q'_h\lw q_h$ and, on applying $f$ to the common segment of length $2h-d(o,r_g)\ge h$, also $p'_h=p_h$.
Lemma~\ref{lem:kappa}(a) applies.

(ii) Here $g\inv o\in\Hh(r_f)$, so $|fg\inv|\le |g|$.
Equality would force $d(o,r_f)=|f|/2$ by Lemma~\ref{lem:hyperbolic}\ref{hyp:tie}, whereas $d(o,r_f)=d(o,r_g)\ge |g|/2>|f|/2$.
Thus $|gf\inv|=|fg\inv|<|g|$.
\end{proof}

\begin{corollary}\label{thm:markowitz}
Let $(\T,o,{<})$ be an ordered tree and let $X$ be a finite subset of $\Autp(\T)$.
There is a finite sequence $X=X_0,X_1,\dots,X_m$ of finite subsets of $\Autp(\T)$ with the following two properties.
\begin{enumerate}[label=\textup{(\alph*)}]
\item For $1\le j\le m$ the set $X_j$ is obtained from $X_{j-1}$ by deleting the identity, by deleting one of two distinct elements of $X_{j-1}$ which are inverse to each other, or by replacing an element $x\in X_{j-1}$ by $xb$ or by $bx$ for some $b\in(X_{j-1}\setminus\{x\})^\pm$.
In particular $\gen{X_j}=\gen X$.
\item Either $X_m$ contains a non-trivial elliptic element, or $X_m$ is reduced with respect to $(\T,o,{<})$; in the latter case $\gen X$ is free with basis $X_m$ and acts freely on $V(\T)$.
\end{enumerate}
If $X$ is contained in a subgroup of $\Autp(\T)$ which is effective with respect to $(\T,o,{<})$, then such a sequence can be computed.
\end{corollary}

\begin{proof}
Delete the identity and one of each pair of distinct elements which are inverse to each other.
Stop if the current set $Y$ contains a non-trivial elliptic element.
Otherwise all elements of $Y$ are hyperbolic and $Y\cap Y\inv=\emptyset$.
If $b$ lowers $r_a$ for some distinct $a,b\in Y^\pm$, then $b\ne a\inv$ by Lemma~\ref{lem:hyperbolic}\ref{hyp:root}, and we apply Lemma~\ref{lem:Hmove}:
replace $a$ by $ab\inv$ in case (i), or $b$ by $ba\inv$ in case (ii), where replacing an element $x\in Y^\pm$ by $x'$ means replacing $x$ by $x'$ if $x\in Y$, and $x\inv$ by $x'^{-1}$ otherwise.
Each of these replacements is of the form described in (a).
Repeat the procedure with the new set.
Each time the deletions have been carried out, either the procedure stops or the lexicographic pair $(|Y|,\{\kappa(x):x\in Y\})$ has decreased, with the multiset order on the second coordinate.
Hence the procedure stops after finitely many steps.
If it stops without a non-trivial elliptic element, then no element of $Y^\pm$ lowers the root of another, so $Y$ is reduced with respect to $(\T,o,{<})$ and Theorem~\ref{thm:freecriterion} applies.
Effectivity follows from Lemma~\ref{lem:effective}.
\end{proof}

This recovers \cite[Theorem~A]{Markowitz} for locally finite trees using the complexity needed below.
For arbitrary simplicial trees one well-orders the neighbours and passes to the barycentric subdivision to obtain a type-preserving action.

\section{Marked systems with unipotent subgroups}\label{sec:marked}

Throughout this section the ordering $(o,{<})$ of $\T_\K$ is suppressed in the notation.

\subsection{Systems and visible conjugates}

\begin{definition}\label{def:unipsub}
Let $\K$ be a non-Archimedean local field.
A \emph{finite unipotent subgroup} of $\SL_2(\K)$ is a non-trivial finite subgroup $Q$ of $U_\xi$ for some end $\xi$ of $\T_\K$.
We write $\xi(Q)=\xi$ and put
\[
  \Bp(Q)=\bigcup_{1\ne e\in Q}\Fix(e).
\]
For a vertex $o$ of $\T_\K$, the vertex $c(Q)=\pi_{\Bp(Q)}(o)$ is the \emph{entry point} of $Q$ with respect to $o$.
\end{definition}

Let $\K$ be a non-Archimedean local field and let $Q$ be a finite unipotent subgroup of $\SL_2(\K)$.
By Lemma~\ref{lem:unipotent}, the end $\xi(Q)$ is unique, $\chr\K=p>0$, and $Q$ is elementary abelian.
The sets $\Fix(e)$, $1\ne e\in Q$, are nested horoballs centred at $\xi(Q)$.
Thus $\Bp(Q)$ is the largest of them and is $Q$-invariant, and the entry point $c(Q)$ of $Q$ with respect to $o$ is the least vertex of $\Bp(Q)$ for every ordering $(o,{<})$ of $\T_\K$ with base vertex $o$.

\begin{definition}\label{def:marked}
Let $\K$ be a non-Archimedean local field.
A \emph{system} in $\SL_2(\K)$ is a tuple $\cS=(P_1,\dots,P_n;F)$ consisting of finite unipotent subgroups $P_1,\dots,P_n$ of $\SL_2(\K)$, called the \emph{primaries} of $\cS$, and a finite subset $F$ of $\SL_2(\K)$;
the list of primaries may be empty.
We put $G(\cS)=\gen{P_1,\dots,P_n,F}$.
The system $\cS$ is \emph{marked} if the ends $\xi(P_i)$ are pairwise distinct, every element of $F$ is hyperbolic, and $F\cap F\inv=\emptyset$.
\end{definition}

Let $\K$ be a non-Archimedean local field.
Each of the following moves transforms a system $\cS=(P_1,\dots,P_n;F)$ in $\SL_2(\K)$ into a system $\cS'$ in $\SL_2(\K)$ with $G(\cS')=G(\cS)$.
\begin{enumerate}[label=\textup{(M\arabic*)}]
\item\label{M1} Replace $f\in F$ by $afb$ or $(afb)\inv$, with $a,b$ generated by the primaries and $F\setminus\{f\}$.
\item\label{M2} Replace $P_i$ by $aP_i a\inv$, with $a$ generated by $F$ and the other primaries.
\item\label{M3} Delete $1$ or one of two distinct inverse elements from $F$, or transfer a non-trivial unipotent element $f\in F$ of finite order to the list of primaries as $\gen f$.
\item\label{M4} Replace two primaries with the same end by the subgroup they generate.
\end{enumerate}
In \ref{M4} the new primary is finite since it is a finitely generated subgroup of $U_\xi\cong(\K,+)$ in positive characteristic.
The moves are modelled on the Nielsen method of Weidmann~\cite{Weidmann}.

\begin{definition}\label{def:visible}
Let $\K$ be a non-Archimedean local field, let $(o,{<})$ be an ordering of $\T_\K$, and let $\cS=(P_1,\dots,P_n;F)$ be a marked system in $\SL_2(\K)$.
For $a\in F^\pm$ let $\ce_a$ be the cut edge of $a$ in the ordered tree $(\T_\K,o,{<})$.
The set $\cQ(\cS)$ of \emph{visible conjugates} of $\cS$ with respect to $(o,{<})$ is the smallest set of finite unipotent subgroups of $\SL_2(\K)$ which contains the primaries of $\cS$ and has the following property:
\[
  Q\in\cQ(\cS),\ a\in F^\pm,\ \ce_a\subseteq\Bp(Q)\ \Longrightarrow\ aQa\inv\in\cQ(\cS) .
\]
The \emph{visibility graph} $\Gamma(\cS)$ of $\cS$ with respect to $(o,{<})$ is the graph with vertex set $\cQ(\cS)$ which has, for every pair $(Q,a)$ with $Q\in\cQ(\cS)$, $a\in F^\pm$ and $\ce_a\subseteq\Bp(Q)$, an edge joining $Q$ and $aQa\inv$;
this edge is labelled $a$ in the direction from $Q$ to $aQa\inv$, and the pairs $(Q,a)$ and $(aQa\inv,a\inv)$ define the same edge.
The \emph{alphabet} of $\cS$ with respect to $(o,{<})$ is
\[
  \cA(\cS)=F^\pm\cup\bigcup_{Q\in\cQ(\cS)}\bigl(Q\setminus\{1\}\bigr)\subseteq G(\cS);
\]
the elements of $\cA(\cS)$ are called the \emph{letters} of $\cS$ with respect to $(o,{<})$;
a letter is either hyperbolic or elliptic.
\end{definition}

The reverse edge exists since $a\ce_a=\ce_{a\inv}$.
The edge condition means that some non-trivial element of $Q$ fixes both endpoints of $\ce_a$.
Equivalently, both $\Bp(Q)$ and $a\Bp(Q)$ meet $U(a)$:
the adjacent intervals $a\inv U(a)$ and $U(a)$ are joined by $\ce_a$, and $\Bp(Q)$ is convex.
See Examples~\ref{ex:crossing} and~\ref{ex:chain}, and Figures~\ref{fig:crossing} and~\ref{fig:chain}.

\begin{definition}\label{def:admissible}
Let $\K$ be a non-Archimedean local field and let $(o,{<})$ be an ordering of $\T_\K$.
A marked system $\cS=(P_1,\dots,P_n;F)$ in $\SL_2(\K)$ is \emph{admissible} with respect to $(o,{<})$ if the following four conditions hold, in which the roots, the visible conjugates and the visibility graph are taken with respect to $(o,{<})$:
\begin{enumerate}[label=\textup{(A\arabic*)}]
\item\label{A1} the roots $r_a$, $a\in F^\pm$, are pairwise incomparable with respect to $\pre$;
\item\label{A2} $\cQ(\cS)$ is finite and the ends $\xi(Q)$, $Q\in\cQ(\cS)$, are pairwise distinct;
\item\label{A3} the horoballs $\Bp(Q)$, $Q\in\cQ(\cS)$, are pairwise disjoint;
\item\label{A4} $\Gamma(\cS)$ is a forest, and every connected component of $\Gamma(\cS)$ contains exactly one primary.
\end{enumerate}
If $\cS$ is admissible with respect to $(o,{<})$, then for $Q\in\cQ(\cS)$ we denote by $i(Q)$ the index of the primary in the connected component of $\Gamma(\cS)$ containing $Q$, and by $g_Q$ the element $a_m\cdots a_1$ of the free group $\Free(F)$ on $F$, where $a_1,\dots,a_m$ are the successive labels of the reduced edge path in $\Gamma(\cS)$ from $P_{i(Q)}$ to $Q$.
The image of $g_Q$ in $\gen F$ is denoted by the same symbol.
\end{definition}

Thus, in the situation of Definition~\ref{def:admissible}, $Q=g_QP_{i(Q)}g_Q\inv$ for every $Q\in\cQ(\cS)$, and $g_{Q'}=a\,g_Q$ in $\Free(F)$ whenever $\Gamma(\cS)$ has an edge from $Q$ to $Q'$ labelled~$a$.

Condition \ref{A2} is included for convenience: it follows from \ref{A3}.
Indeed, horoballs with the same centre are nested, and the horoball $\Bp(Q)$ of every visible conjugate $Q$ which is not a primary contains one of the finitely many cut edges $\ce_a$, $a\in F^\pm$.

Let $\K$ be a non-Archimedean local field, let $(o,{<})$ be an ordering of $\T_\K$, and let $\cS=(P_1,\dots,P_n;F)$ be a marked system in $\SL_2(\K)$ which satisfies \ref{A1} with respect to $(o,{<})$.
Then the images of the elements of $F^\pm$ in $\Autp(\T_\K)$ have pairwise distinct roots.
By Theorem~\ref{thm:freecriterion} these images generate a free group with basis the image of $F$ which acts freely on $V(\T_\K)$.
Thus $\gen F$ is free on $F$, and all non-trivial elements of $\gen F$ are hyperbolic.

\begin{algorithm}\label{alg:admissible}
\emph{Input:} a non-Archimedean local field $\K$, an ordering $(o,{<})$ of $\T_\K$, and a marked system $\cS=(P_1,\dots,P_n;F)$ in $\SL_2(\K)$ which satisfies \ref{A1} with respect to $(o,{<})$ and for which $G(\cS)$ has unipotent torsion.
The cut edges $\ce_a$, $a\in F^\pm$, are taken with respect to $(o,{<})$.

The algorithm records triples $(Q,i,g)$, where $1\le i\le n$, $g$ is a reduced word in $\Free(F)$ and $Q=gP_ig\inv$, and edges between recorded triples labelled by elements of $F^\pm$.
To \emph{compare} two finite unipotent subgroups with distinct ends means to test whether the horoballs $\Bp$ of the two groups intersect and, if they do, to stop and return a product $uu'$ of non-trivial elements $u,u'$ of the two groups such that $uu'$ is elliptic.
\begin{enumerate}[label=\textup{(\arabic*)}]
\item Compare the primaries pairwise, then record the triples $(P_i,i,1)$, $1\le i\le n$.
\item Take the recorded triples $(Q,i,g)$ in the order in which they are recorded, including those recorded during this step.
For each $a\in F^\pm$ with $\ce_a\subseteq\Bp(Q)$ do the following once, except that the letter $a=b\inv$ is skipped if $(Q,i,g)$ was recorded in step~\textup{(i)} below by conjugating a recorded triple $(Q_0,i,g_0)$ by the letter $b$, so that $g=bg_0$.
Put $Q'=aQa\inv$.
\begin{enumerate}[label=\textup{(\roman*)}]
\item If the end of $Q'$ is not the end of the group of a recorded triple, compare $Q'$ with the group of every recorded triple, and then record $(Q',i,ag)$ together with an edge from $(Q,i,g)$ to $(Q',i,ag)$ labelled $a$.
\item Otherwise, let $(Q'',j,g'')$ be the recorded triple with $\xi(Q'')=\xi(Q')$ and put $h=(g'')\inv ag$.
Stop, and return $(i,j,h)$ if $i\ne j$, and $(u,h)$ for some $1\ne u\in P_i$ if $i=j$.
\end{enumerate}
\item When this has been done for every recorded triple, return the set $\cQ$ of the groups $Q$ of the recorded triples $(Q,i,g)$ and the graph $\Gamma$ with vertex set $\cQ$ whose edges are the recorded edges.
\end{enumerate}
\end{algorithm}

\begin{lemma}\label{lem:admissible}
Let $\K$ be a non-Archimedean local field, let $(o,{<})$ be an ordering of $\T_\K$, and let $\cS=(P_1,\dots,P_n;F)$ be a marked system in $\SL_2(\K)$ which satisfies \textup{\ref{A1}} with respect to $(o,{<})$ and for which $G(\cS)$ has unipotent torsion.
Then Algorithm~\textup{\ref{alg:admissible}}, applied to $\K$, $(o,{<})$ and $\cS$, terminates and returns one of the following.
\begin{enumerate}[label=\textup{(\alph*)}]
\item A pair $(\cQ,\Gamma)$ in which $\cQ$ is the set $\cQ(\cS)$ of visible conjugates of $\cS$ with respect to $(o,{<})$, which is finite, and $\Gamma$ is the visibility graph $\Gamma(\cS)$ of $\cS$ with respect to $(o,{<})$.
In this case $\cS$ is admissible with respect to $(o,{<})$.
\item A certificate of indiscreteness for $G(\cS)$.
\item A triple $(i,j,h)$ with $i\ne j$ and $h\in\gen F$ such that $hP_ih\inv$ and $P_j$ have the same end.
\end{enumerate}
In cases \textup{(b)} and \textup{(c)}, the system $\cS$ is not admissible with respect to $(o,{<})$.
\end{lemma}

\begin{proof}
By Lemmas~\ref{lem:unipotent}\ref{uni:diff} and~\ref{lem:C1}\ref{C1:prod}, the horoballs of two finite unipotent subgroups of $G(\cS)$ with distinct ends intersect if and only if the two groups contain non-trivial elements whose product is elliptic, and this product is a certificate of indiscreteness.
Thus a product returned by a comparison is as in~(b).

Throughout the run the following three properties hold.
\begin{enumerate}[label=\textup{(I\arabic*)}]
\item\label{I1} The groups of the recorded triples have pairwise distinct ends.
\item\label{I2} The groups of the recorded triples have pairwise disjoint horoballs $\Bp$.
\item\label{I3} Every recorded word is reduced.
A recorded triple with index $i$ and non-empty word $g=bg_0$, $b\in F^\pm$, was recorded in step~(2)(i) by conjugating a recorded triple with index $i$ and word $g_0$ by the letter $b$, and distinct recorded triples with the same index have distinct words.
\end{enumerate}
Property \ref{I1} holds by the test in step~(2)(i), and \ref{I2} holds by the comparisons in steps~(1) and~(2)(i), since a comparison which finds an intersection stops the algorithm.
The word $ag$ recorded in step~(2)(i) is reduced because the letter inverse to the first letter of $g$ is skipped, and the second assertion of \ref{I3} holds by construction.
If two distinct recorded triples had the same index and the same word, this word would be non-empty, say $bg_0$, and by induction on the length of words both triples would have been recorded by conjugating the unique recorded triple with this index and word $g_0$ by the letter $b$, whereas each conjugation is carried out only once.

Suppose that, in step~(2)(ii), the end of $Q'$ equals that of a recorded triple $(Q'',j,g'')$.
Then $h\,\xi(P_i)=\xi(P_j)$.
For $i\ne j$ this is outcome~(c).
For $i=j$ we have $g''\ne ag$: otherwise, by \ref{I3}, the triple $(Q'',i,ag)$ would have been recorded by conjugating $(Q,i,g)$ by $a$, and this conjugation is carried out only once and is the one in progress.
Hence $h\ne1$ in $\Free(F)$, so the image of $h$ in $G(\cS)$ is hyperbolic by \ref{A1}, and $(u,h)$ is a certificate of type~\ref{C2} for every $1\ne u\in P_i$.

For each $f\in F$, orient every recorded edge with label $f$ or $f\inv$ in the direction labelled $f$.
The horoball of the group of the initial triple of this edge contains $\ce_f$, since $a\ce_a=\ce_{a\inv}$ for $a\in F^\pm$.
By \ref{I2} this group, and hence the edge, is unique.
The recorded triples and edges therefore form a forest with at most $|F|$ edges and at most $n+|F|$ vertices, so the algorithm terminates.
If the algorithm reaches step~(3), every conjugation of step~(2) has been carried out or is the reverse of a recorded edge.
Thus the set of the groups of the recorded triples is $\cQ(\cS)$, the forest obtained is exactly $\Gamma(\cS)$, and \ref{A2}--\ref{A4} hold by \ref{I1}, \ref{I2} and the construction.

An intersection of horoballs at distinct ends violates~\ref{A3}.
At a repeated end, $Q'\ne Q''$ violates~\ref{A2}.
If $Q'=Q''$, the edge of $\Gamma(\cS)$ defined by the pair $(Q,a)$ either joins two trees of the recorded forest or closes a cycle in one tree;
in either case \ref{A4} fails.
\end{proof}

\subsection{Reduced systems}
\begin{definition}\label{def:reduced}
Let $\K$ be a non-Archimedean local field and let $(o,{<})$ be an ordering of $\T_\K$.
A system $\cS=(P_1,\dots,P_n;F)$ in $\SL_2(\K)$ is \emph{reduced} with respect to $(o,{<})$ if $\cS$ is admissible with respect to $(o,{<})$ and the letters of $\cS$ with respect to $(o,{<})$ satisfy the following three conditions, in which roots, lowering and entry points are taken with respect to $(o,{<})$:
\begin{enumerate}[label=\textup{(R\arabic*)}]
\item\label{R1} no hyperbolic letter $b$ lowers the root $r_a$ of a hyperbolic letter $a\ne b$ \textup{(}this is a reformulation of~\textup{\ref{A1})};
\item\label{R2} no elliptic letter lowers the root $r_a$ of a hyperbolic letter $a$;
\item\label{R3} no letter lowers the entry point $c(P_i)$ of a primary $P_i$.
\end{enumerate}
\end{definition}

Condition \ref{R2} involves the elements of all visible conjugates.
If $n=0$ and $\cS$ is reduced with respect to $(o,{<})$, then the image of $F$ in $\Autp(\T_\K)$ is reduced with respect to $(\T_\K,o,{<})$ in the sense of Definition~\ref{def:reducedhyp}.

\begin{theorem}\label{thm:criterion}
Let $\K$ be a non-Archimedean local field, let $(o,{<})$ be an ordering of $\T_\K$, and let $\cS=(P_1,\dots,P_n;F)$ be a system in $\SL_2(\K)$ which is reduced with respect to $(o,{<})$.
Let $G=G(\cS)$, and let $\cQ=\cQ(\cS)$ and $\cA=\cA(\cS)$ be the set of visible conjugates and the alphabet of $\cS$ with respect to $(o,{<})$.
\begin{enumerate}[label=\textup{(\roman*)}]
\item\label{crit:fd} Every $G$-orbit of vertices of $\T_\K$ contains exactly one $\cA$-minimal vertex.
Thus the set $D(\cA)=V(\T_\K)\setminus\bigcup_{a\in\cA}\Low(a)$, which is a subtree of $\T_\K$ containing $o$, is a strict fundamental domain for the action of $G$ on~$V(\T_\K)$.
\item\label{crit:stab} Let $w\in D(\cA)$.
If $w\in\Bp(Q)$ for some $Q\in\cQ$, then this $Q$ is unique and $G_w=\{e\in Q:ew=w\}$;
otherwise $G_w=1$.
In particular $G$ is discrete.
\item\label{crit:free} The natural homomorphism $P_1*\dots*P_n*\Free(F)\to G$, where $\Free(F)$ is the free group on $F$, is an isomorphism.
\item\label{crit:max} For every $i$ we have $P_i=G\cap U_{\xi(P_i)}$, and every non-trivial elliptic element of $G$ is conjugate in $G$ to an element of $P_i$ for exactly one index $i$.
In particular $G$ has unipotent torsion.
\end{enumerate}
\end{theorem}

\begin{lemma}\label{lem:claims}
Let $\K$ be a non-Archimedean local field, let $(o,{<})$ be an ordering of $\T_\K$, and let $\cS=(P_1,\dots,P_n;F)$ be a system in $\SL_2(\K)$ which is reduced with respect to $(o,{<})$.
Let $Q\in\cQ(\cS)$ and $1\ne e\in Q$.
In parts \textup{(a)} and \textup{(b)} let $a\in F^\pm$.
\begin{enumerate}[label=\textup{(\alph*)}]
\item\label{cl:zero} If\/ $\Fix(e)\cap\Hh(r_a)=\emptyset$, then $\Low(e)\cap\Low(a)=\emptyset$.
\item\label{cl:one} Either $\ce_a\subseteq\Bp(Q)$, or $\Bp(Q)\cap\Hh(r_a)=\emptyset$.
\item\label{cl:two} If $Q'\in\cQ(\cS)$ and $Q'\ne Q$, then $\Low(e)\cap\Bp(Q')=\emptyset$.
\end{enumerate}
\end{lemma}

\begin{proof}
\ref{cl:zero} Suppose $w\in\Low(e)\cap\Low(a)$.
By Lemma~\ref{lem:elliptic}, $w\in\Hh(r)$ for a root $r$ of $e$, and $\pa r\in\Fix(e)$.
The vertices $r$ and $r_a$ both lie on $[o,w]$.
If $r_a\spre r$ then $\pa r\in\Fix(e)\cap\Hh(r_a)$, contrary to the hypothesis.
Hence $r\pre r_a$, so $e$ lowers $r_a$ by Lemma~\ref{lem:monotone}, contradicting~\ref{R2}.

\ref{cl:one} The half-tree $\Hh(r_a)$ is separated from its complement by the edge $\ce_a$.
So if the subtree $\Bp(Q)$ meets $\Hh(r_a)$ and does not contain $\ce_a$, then $\Bp(Q)\subseteq\Hh(r_a)=\Low(a)$.
If $Q$ is a primary, then $a$ lowers $c(Q)$, contradicting~\ref{R3}.
Otherwise $Q=bQ_1b\inv$ for an edge of $\Gamma(\cS)$ from $Q_1$ to $Q$ with label $b$, so $\ce_{b\inv}\subseteq\Bp(Q)\subseteq\Hh(r_a)$.
Then $r_a\pre r_{b\inv}$, hence $b\inv=a$ by~\ref{R1};
but $\pa{r_a}\notin\Hh(r_a)$, a contradiction.

\ref{cl:two} Suppose $w\in\Low(e)\cap\Bp(Q')$, and let $r$ be the root of $e$ with $w\in\Hh(r)$.
The subtree $\Bp(Q')$ does not contain $\pa r\in\Bp(Q)$ by~\ref{A3}, so $\Bp(Q')\subseteq\Hh(r)\subseteq\Low(e)$.
If $Q'$ is a primary, $e$ lowers $c(Q')$, contradicting~\ref{R3}.
Otherwise $\Bp(Q')$ contains a cut edge $\ce_b$, $b\in F^\pm$, as in the proof of~\ref{cl:one}, so $e$ lowers $r_b$, contradicting~\ref{R2}.
\end{proof}

\begin{proof}[Proof of Theorem~\textup{\ref{thm:criterion}}]
Put $\wh G=P_1*\dots*P_n*\Free(F)$ and let $\pi\colon\wh G\to G$ be the natural map.
Lift each $a\in F^\pm$ to the corresponding letter $\wh a$ in $\Free(F)$, and lift each $1\ne e\in Q$ to $\wh e=g_Q\,e_0\,g_Q\inv\in\wh G$, where $g_Q\in\Free(F)$ and $e_0=\pi(g_Q)\inv e\,\pi(g_Q)$ is regarded as an element of the factor $P_{i(Q)}$ of $\wh G$.
By \ref{A3} each elliptic letter belongs to a unique $Q$.
These lifts define a map $\iota\colon\cA\to\wh G$ which commutes with inversion and whose image generates $\wh G$.
Thus $(G,V(\T_\K),\lw,\cA,\wh G,\pi,\iota)$ is a descent system, where $\lw$ is the shortlex order of $(\T_\K,o,{<})$.
On each $Q$ the lift extends to a homomorphism with left inverse $\pi$.
Along each edge $Q\longrightarrow aQa\inv$ we have $g_{aQa\inv}=ag_Q$, whence
\begin{equation}\label{eq:conjrel}
 \wh{aea\inv}\,\wh a=\wh a\,\wh e\qquad(1\ne e\in Q).
\end{equation}

We verify \textup{(LC)}.
Distinct hyperbolic letters cannot lower the same vertex $w$ by \ref{A1}.
Nor can elliptic letters $e\in Q$, $e'\in Q'$ with $Q\ne Q'$:
their lowering roots on $[o,w]$ have parents in the disjoint horoballs $\Bp(Q),\Bp(Q')$, so the deeper parent lies in the lowering set of the other letter, contrary to Lemma~\ref{lem:claims}\ref{cl:two}.
For $e,e'\in Q$, if $ew\gw e'w$ the single letter $e'e\inv$ descends from $ew$ to $e'w$ and its lift is $\wh{e'}\,\wh e\inv$.
The reverse inequality is symmetric.
If $ew=e'w$, this same lifted element belongs to $S(ew)$ (and is $1$ if $e=e'$).

Suppose now that $a\in F^\pm$ and $e\in Q$ both lower $w$.
By Lemma~\ref{lem:claims}\ref{cl:zero},\ref{cl:one}, $\ce_a\subseteq\Bp(Q)$.
Set $e'=aea\inv$ and $x=aew=e'aw$;
thus $e'$ is a letter.
We claim that $x\lw ew$ or $x\lw aw$.
Otherwise $x$ strictly exceeds both vertices, since $a$ is hyperbolic and $ew\ne w$.
Hence $ew\notin\Hh(r_a)$ although $w\in\Hh(r_a)$.
The subtree $\Fix(e)$ meets $\Hh(r_a)$ by Lemma~\ref{lem:claims}\ref{cl:zero}.
If it met the complement, $e$ would fix the cut edge pointwise and preserve $\Hh(r_a)$.
Thus $\Fix(e)\subseteq\Hh(r_a)$ and, by Lemma~\ref{lem:hyperbolic}\ref{hyp:pair}, $\Fix(e'^{-1})=a\Fix(e)$ is disjoint from $\Hh(r_{a\inv})$.
Yet $a\inv$ and $e'^{-1}$ both lower $x$, contradicting Lemma~\ref{lem:claims}\ref{cl:zero}.
This proves the claim.
Since $x\ne ew$ and $x\ne aw$, exactly one of the following three cases occurs, and in each of them \textup{(LC)} holds for the letters $a$ and $e$ with $\sigma=1$ by~\eqref{eq:conjrel}.
If $x\lw ew$ and $x\lw aw$, the descent $e'$ from $aw$ and the descent $a$ from $ew$ both end at $x$, and $\wh{e'}\,\wh a=\wh a\,\wh e$.
If $aw\lw x\lw ew$, the empty descent from $aw$ and the descent $a,e'^{-1}$ from $ew$ both end at $aw$, and $\wh a=\wh{e'}\inv\wh a\,\wh e$.
If $ew\lw x\lw aw$, the descent $e',a\inv$ from $aw$ and the empty descent from $ew$ both end at $ew$, and $\wh a\inv\wh{e'}\,\wh a=\wh e$.

For \textup{(ST)}, let $s$ be a letter fixing $w$ and let $a$ be a letter lowering $w$.
Then $s$ is elliptic; let $Q\in\cQ$ be the visible conjugate containing $s$.
If $a$ is hyperbolic then $w\in\Bp(Q)\cap\Hh(r_a)$, so Lemma~\ref{lem:claims}\ref{cl:one} and~\eqref{eq:conjrel} give $\wh a\wh s\wh a\inv=\wh{asa\inv}\in S(aw)$.
If $a$ is elliptic, then $a\in Q$ by Lemma~\ref{lem:claims}\ref{cl:two}, so the same identity holds since the lift on $Q$ is a homomorphism.
The empty descent suffices in both cases.

Proposition~\ref{prop:confluence} gives the first assertion of \ref{crit:fd} and identifies each stabiliser over $w\in D(\cA)$ with the group generated by the letters fixing $w$.
The set $D(\cA)$ is a subtree containing $o$ by Lemma~\ref{lem:monotone}\ref{mon:c}.
By \ref{A3} such letters lie in a single $Q$, when they exist.
This gives \ref{crit:stab} by Lemma~\ref{lem:discrete}.
In particular $S(o)$ lies in a lifted copy of $Q$ or is trivial, so $\pi$ is injective on $S(o)$ and \ref{crit:free} follows from Proposition~\ref{prop:confluence}.

For \ref{crit:max}, let $1\ne u\in G\cap U_{\xi(P_i)}$.
The element $u$ and $P_i$ fix a common vertex $w$, since their fixed horoballs have the same centre.
By \ref{crit:stab} the group $G_w$ lies in a conjugate of a primary.
This conjugate contains $P_i$ and therefore equals $P_i$, by the normal form for a free product.
Thus $u\in P_i$.
Every non-trivial elliptic element belongs to a vertex stabiliser and consequently to a conjugate of a primary;
the same normal form gives uniqueness of the index of this primary.
In particular every non-trivial element of finite order of $G$, being elliptic, is unipotent.
\end{proof}

\section{The reduction algorithm}\label{sec:algorithm}

\begin{lemma}\label{lem:Emove}
Let $(\T,o,{<})$ be an ordered tree, let $f\in\Autp(\T)$ be hyperbolic and let $e\in\Autp(\T)$ be an elliptic element which lowers the root $r_f$ of $f$.
Then $f'=fe\inv$ satisfies $|f'|\le|f|$, and if $f'$ is hyperbolic then $\kappa(f')<\kappa(f)$.
\end{lemma}

\begin{proof}
Put $|f|=2h$, $y=f\inv o$, and use the notation $(p_i),(q_i)$ of Lemma~\ref{lem:hyperbolic}.
There is a lowering root $r$ of $e$ with $r\pre r_f\pre y$.
The parent $z=q_m$ of $r$ lies in $\Fix(e)$ and is the projection of $y$ to $\Fix(e)$, and $m\le h$ since $d(o,r_f)\le h+1$.
We have $f'^{-1}o=ey\lw y$, so $|f'|\le|f|$.
Suppose equality holds and $f'$ is hyperbolic.
By Lemma~\ref{lem:elliptic}, $er$ is a child of $z$ preceding $r$.
Thus $[o,ey]$ follows $[o,z]$ and then $e[z,y]$, and its vertices $q'_i$ equal $q_i$ for $i\le m$ and precede $q_i$ for $i>m$.
Applying $e\inv$ shows that $[y,e\inv o]$ and $[y,o]$ start with $[y,z]$.
Their images under $f$ therefore have the same first $2h-m\ge h$ edges, so $p'_h=p_h$.
If $m<h$, apply Lemma~\ref{lem:kappa}(a).
If $m=h$, then $r=r_f=q_{h+1}$, $q_h\lw p_h$, and $q'_{h+1}\lw q_{h+1}$, so Lemma~\ref{lem:kappa}(b) applies.
\end{proof}

\begin{algorithm}\label{alg:main}
\emph{Input:} a non-Archimedean local field $\K$, an ordering $(o,{<})$ of $\T_\K$, and a finite subset $X$ of $\SL_2(\K)$ such that $\gen X$ has unipotent torsion.

\emph{Output:} either a certificate of indiscreteness for $\gen X$, or a system $\cS$ in $\SL_2(\K)$ which is reduced with respect to $(o,{<})$ and satisfies $G(\cS)=\gen X$.

\emph{Initialisation:} let $\cS=(P_1,\dots,P_n;F)$ be the system in $\SL_2(\K)$ with $n=0$ and $F=X$.
In the steps below, roots, entry points, visible conjugates and letters are taken with respect to $(o,{<})$.
\begin{enumerate}[label=\textup{(\arabic*)}]
\item\label{st:tidy} Apply the following operations to $\cS$ as long as possible.
If $F$ contains a non-trivial elliptic element $f$, return $f$ unless $\chr\K>0$ and $f$ is unipotent, in which case delete $f$ from $F$ and add $\gen f$ to the list of primaries.
If $F$ contains the trivial element, delete it, and if $F$ contains elements $f\ne g$ with $g=f\inv$, delete $g$.
If two primaries have the same end, replace them by the subgroup they generate.
\item\label{st:R1} If there are $a,b\in F^\pm$ with $b\notin\{a,a\inv\}$ such that $b$ lowers $r_a$:
if $r_b\ne r_a$ or $|b|\le|a|$, replace $a$ by $ab\inv$, otherwise replace $b$ by $ba\inv$;
go to~\textup{\ref{st:tidy}}.
\item\label{st:adm} Apply Algorithm~\textup{\ref{alg:admissible}} to $\K$, $(o,{<})$ and $\cS$.
If it returns a product $uu'$ or a pair $(u,h)$, return it.
If it returns a triple $(i,j,h)$ with $i\ne j$, replace $P_i$ by $hP_ih\inv$ and go to~\textup{\ref{st:tidy}}.
Otherwise $\cS$ is admissible with respect to $(o,{<})$, and Algorithm~\textup{\ref{alg:admissible}} has returned $\cQ(\cS)$ and $\Gamma(\cS)$.
\item\label{st:R2} If there are $a\in F^\pm$, $Q\in\cQ(\cS)$, and $e\in Q\setminus\{1\}$ such that $e$ lowers $r_a$:
replace the primary $P_{i(Q)}$ by $Q$, then replace $a$ by $ae\inv$, and go to~\textup{\ref{st:tidy}}.
\item\label{st:R3} If there are a primary $P_i$ and a letter $a\in\cA(\cS)$ such that $a$ lowers $c(P_i)$:
replace $P_i$ by $aP_ia\inv$ and go to~\textup{\ref{st:tidy}}.
\item\label{st:out} Return the system $\cS$.
\end{enumerate}
For $a\in F^\pm$, replacing $a$ by $a'$ means replacing $a$ by $a'$ if $a\in F$, and $a\inv$ by $a'^{-1}$ otherwise.
\end{algorithm}

If $\chr\K=0$, no primary is ever created: as soon as $F$ contains a non-trivial elliptic element, step~\ref{st:tidy} returns it; Algorithm~\ref{alg:admissible} returns the empty set and the empty graph, and steps~\ref{st:R2} and~\ref{st:R3} make no replacement.
In this case $\gen X$ is torsion-free by Lemma~\ref{lem:unipotent}\ref{uni:order}, so that $\gen X$ acts faithfully on $\T_\K$, and Algorithm~\ref{alg:main} is the procedure in the proof of Corollary~\ref{thm:markowitz}, applied to the image of $X$ in $\Autp(\T_\K)$.

\begin{definition}\label{def:Omega}
Let $\K$ be a non-Archimedean local field, let $(o,{<})$ be an ordering of $\T_\K$, and let $\cS=(P_1,\dots,P_n;F)$ be a marked system in $\SL_2(\K)$.
The \emph{complexity} of $\cS$ with respect to $(o,{<})$ is the triple
\[
  \Omega(\cS)=\bigl(|F|,\ \{\kappa(f):f\in F\},\ \{c(P_i):1\le i\le n\}\bigr),
\]
in which the second coordinate is the multiset of the complexities of the elements of $F$ in the ordered tree $(\T_\K,o,{<})$ \textup{(}Definition~\textup{\ref{def:kappa})} and the third coordinate is the multiset of the entry points of the primaries with respect to $o$.
Complexities of marked systems are compared lexicographically; the second and third coordinates are compared in the multiset extensions~\cite{DershowitzManna} of the order of Definition~\ref{def:kappa} and of the shortlex order $\lw$, respectively.
The resulting order is well-founded.
\end{definition}

\begin{proof}[Proof of Theorem~\textup{\ref{thm:B}}]
Step~\ref{st:tidy} produces a marked system unless it returns an element.
If step~\ref{st:R1} makes no replacement, \ref{A1} holds:
inverse hyperbolic letters already have disjoint lowering sets.
Thus Lemma~\ref{lem:admissible} applies in step~\ref{st:adm}.

The group generated is preserved.
This is immediate for the first three steps.
In step~\ref{st:R2} we first conjugate $P_{i(Q)}$ by $g_Q\in\gen F$, after which $e$ lies in a primary and \ref{M1} applies.
In step~\ref{st:R3} it suffices to show that an elliptic letter $a\in Q$ lowering $c(P_i)$ satisfies $i(Q)\ne i$.
Indeed, if $Q=P_i$, then $a$ preserves $\Bp(P_i)$ and cannot lower the least vertex $c(P_i)$ of $\Bp(P_i)$.
If $Q\ne P_i$ but $i(Q)=i$, the path from $P_i$ to $Q$ starts with some label $b$, so $r_b\in\Bp(P_i)$.
As $c(P_i)\pre r_b$, Lemma~\ref{lem:monotone} implies that $a$ lowers $r_b$, contrary to \ref{R2}.
Thus \ref{M2} applies.

Step~\ref{st:tidy} terminates since the pair $(|F|,n)$ decreases lexicographically.
Compare the complexities $\Omega(\cS)$ (Definition~\ref{def:Omega}) of the marked systems obtained on successive completions of step~\ref{st:tidy}.
After a replacement in step~\ref{st:R1} or~\ref{st:R2}, either $|F|$ has decreased or the second coordinate has decreased by Lemmas~\ref{lem:Hmove} and~\ref{lem:Emove}.
After a replacement in step~\ref{st:adm}, step~\ref{st:tidy} replaces $hP_ih\inv$ and $P_j$ by a primary containing $P_j$, hence with entry point at most $c(P_j)$;
the third coordinate decreases.
In step~\ref{st:R3}, $c(aP_i a\inv)\lweq ac(P_i)\lw c(P_i)$, and a subsequent merge in step~\ref{st:tidy} can only decrease the third coordinate further.
The first two coordinates are unchanged in the last two cases.
Since the order on complexities is well-founded, the algorithm terminates.

An element returned in step~\ref{st:tidy} is a certificate by Lemma~\ref{lem:C1}\ref{C1:rec}, and those returned in step~\ref{st:adm} are certificates by Lemma~\ref{lem:admissible}.
Otherwise the terminal system $\cS=(P_1,\dots,P_n;F)$ is reduced with respect to $(o,{<})$ by construction, and $G(\cS)=G$.
The assertions of outcome~(2) follow from Theorem~\ref{thm:criterion} and from the properties of finite unipotent subgroups stated after Definition~\ref{def:unipsub}.
In characteristic $p>0$, adjoining an $\F_p$-basis of each primary to $F$ gives a finite generating set of $G$.

Finally, over an effective subfield one tests unipotence by the trace and compares the fixed ends of non-trivial unipotents by testing commutativity (Lemma~\ref{lem:unipotent}).
Every primary is a finite set of matrices.
By Lemma~\ref{lem:effective} one can test ellipticity and compute cut edges.
Since the fixed horoballs of the non-trivial elements of $Q$ are nested, $c(Q)=[o,eo]_{|e|/2}$ for $1\ne e\in Q$ of least displacement.
Lemma~\ref{lem:effective} computes images of these vertices and of cut-edge endpoints, so all lowering and containment tests are effective.
Intersection of two horoballs at distinct ends is tested by the products in Algorithm~\ref{alg:admissible}.
The resulting finite alphabet describes the fundamental domain by \ref{crit:fd} of Theorem~\ref{thm:criterion} and its stabilisers by \ref{crit:stab}.
All generated elements can be recorded as words in the input.
\end{proof}

\begin{remark}\label{rem:hypothesis}
The unipotent torsion hypothesis in Lemma~\ref{lem:admissible} and Theorem~\ref{thm:B} ensures, by Lemma~\ref{lem:C1}, that the elliptic elements returned in step~\ref{st:tidy} or by a comparison in Algorithm~\ref{alg:admissible} have infinite order.
Neither termination nor Theorem~\ref{thm:criterion} requires this hypothesis.
Thus for arbitrary finite $X\subseteq\SL_2(\K)$ every run of Algorithm~\ref{alg:main} still terminates and returns one of the following.
\begin{enumerate}[label=\textup{(\arabic*)}]
\item A pair $(u,h)$ as in \ref{C2} of Definition~\ref{def:certificate} for $\gen X$.
Then $\gen X$ is not discrete by Lemma~\ref{lem:certificate}.
\item A system $\cS$ in $\SL_2(\K)$ which is reduced with respect to $(o,{<})$ and satisfies $G(\cS)=\gen X$.
Then $\gen X$ is discrete and has unipotent torsion by Theorem~\ref{thm:criterion}.
\item A non-trivial elliptic element $g$ of $\gen X$ which is not a unipotent element of finite order.
Then $\gen X$ is not discrete if $g$ has infinite order, by Lemma~\ref{lem:discrete}, and $\gen X$ does not have unipotent torsion if $g$ has finite order.
\end{enumerate}
In characteristic $p>0$, $g$ in (3) has finite order if and only if $(\tr g)^q=\tr g$.
Indeed, if $g$ has finite order, then so do its eigenvalues;
conversely, if both eigenvalues of $g$ are roots of unity, then some power of $g$ is unipotent, and hence $g$ has finite order by Lemma~\ref{lem:unipotent}\ref{uni:order}.
Both eigenvalues are roots of unity if and only if $\tr g$ is algebraic over $\F_p$, since they are the roots of $x^2-(\tr g)x+1$ and the non-zero elements algebraic over $\F_p$ are exactly the roots of unity.
Finally, $\tr g$ is algebraic over $\F_p$ if and only if $(\tr g)^q=\tr g$, since every finite subfield of $\K$ embeds in the residue field.
Over a number field $k$, a matrix of finite order $m$ in $\SL_2(k)$ is diagonalisable over $\overline{k}$ with both eigenvalues of order $m$, so it suffices to test $g^m=1$ for the finitely many $m$ with $\varphi(m)\le 2[k:\Q]$.
Thus for the inputs of Theorem~\ref{thm:A} one may first run Algorithm~\ref{alg:main} on $X$ itself and resort to Lemma~\ref{lem:selbergeff} only in case (3) with $g$ of finite order.
\end{remark}

\begin{corollary}\label{cor:membership}
Let $\K$ be a non-Archimedean local field, let $(o,{<})$ be an ordering of $\T_\K$, and let $\cS=(P_1,\dots,P_n;F)$ be a system in $\SL_2(\K)$ which is reduced with respect to $(o,{<})$.
Let $G=G(\cS)$ and let $\cA=\cA(\cS)$ be the alphabet of $\cS$ with respect to $(o,{<})$.
Let $g\in\SL_2(\K)$, and let $a_1,\dots,a_r\in\cA$ be letters such that
\[
  go\gw a_1go\gw a_2a_1go\gw\dots\gw a_r\cdots a_1go
\]
and such that the vertex $a_r\cdots a_1go$ is $\cA$-minimal.
Then $g\in G$ if and only if the element $u=a_r\cdots a_1g$ is the identity or an elliptic letter fixing $o$.
In this case $g=a_1\inv\cdots a_r\inv u$.
Such letters $a_1,\dots,a_r$ exist for every $g\in\SL_2(\K)$.
They can be computed, together with $u$, if the entries of $g$ and of the elements of $P_1,\dots,P_n$ and $F$ lie in a subfield of $\K$ which is effective with respect to $(o,{<})$.
\end{corollary}

\begin{proof}
Letters $a_1,\dots,a_r$ as in the statement are obtained by applying lowering letters successively, starting at $go$, until an $\cA$-minimal vertex is reached; this happens after finitely many steps because $\lw$ is a well-order.
If $g\in G$, the vertex $a_r\cdots a_1go$ is $o$ by Theorem~\ref{thm:criterion}\ref{crit:fd}, since $o$ is $\cA$-minimal, and the elliptic letters fixing $o$, together with $1$, constitute $G_o$ by Theorem~\ref{thm:criterion}\ref{crit:stab}.
The converse follows from the factorisation of $g$.
Each elliptic letter has the form $g_Q e_0 g_Q\inv$ for $e_0$ in a primary.
Lemma~\ref{lem:effective} computes the successive vertices over an effective subfield, and the final comparison of matrices is exact.
\end{proof}

\begin{proof}[Proof of Theorems~\textup{\ref{thm:A}} and~\textup{\ref{thm:C}}]
Let $G=\gen X$.
Choose a uniformiser $\varpi\in k$ of $\K$, a set $R\subset k\cap\OO$ of representatives of $\OO/\pp$ with $0\in R$, and a total order $\leqslant$ on $R$, and let $(o,{<})$ be the standard ordering of $\T_\K$ associated with $(\varpi,R,\leqslant)$.
By Lemma~\ref{lem:global} the field $k$ is effective with respect to $(o,{<})$.
By Lemma~\ref{lem:selbergeff} we can compute a finite generating set $X_0$ of a normal subgroup $G_0$ of finite index of $G$ which has unipotent torsion, and coset representatives $t_1,\dots,t_m$ of $G_0$ in $G$, all given as words in the elements of $X\cup X\inv$.
Apply Algorithm~\ref{alg:main} to $\K$, $(o,{<})$ and $X_0$.
By Theorem~\ref{thm:B} it terminates, and all steps can be carried out effectively.
If it returns a certificate of indiscreteness for $G_0$, then $G_0$ is not discrete, and neither is $G$ by Lemma~\ref{lem:discrete}.
Otherwise it returns a system $\cS$ which is reduced with respect to $(o,{<})$ and satisfies $G(\cS)=G_0$;
then $G_0$ is discrete by Theorem~\ref{thm:criterion}\ref{crit:stab}, and so is $G$ by Lemma~\ref{lem:discrete}.
This proves Theorem~\ref{thm:A}.

Suppose now that $G$ is discrete, and let $\cS$ be the system returned by Algorithm~\ref{alg:main}, which is reduced with respect to $(o,{<})$ and satisfies $G(\cS)=G_0$.
Since $G$ is the union of the cosets $G_0t_j$, an element $g\in\SL_2(k)$ lies in $G$ if and only if $gt_j\inv\in G_0$ for some $j\in\{1,\dots,m\}$.
These $m$ conditions are tested by Corollary~\ref{cor:membership}.
The moves of Algorithm~\ref{alg:main} express the elements of the primaries of $\cS$ and of $F$, and hence all letters of $\cS$, as words in the elements of $X\cup X\inv$.
If $gt_j\inv\in G_0$, the factorisation of $gt_j\inv$ in Corollary~\ref{cor:membership}, multiplied by the word for $t_j$, therefore gives a word for $g$.
This proves Theorem~\ref{thm:C}.
\end{proof}

\begin{remark}\label{rem:generality}
The proof of Theorems~\ref{thm:A} and~\ref{thm:C} uses the global field $k$ only through Lemmas~\ref{lem:selbergeff} and~\ref{lem:global}.
It applies to every subfield $k$ of $\K$ which is effective with respect to an ordering $(o,{<})$ of $\T_\K$ and for which the reductions in the proof of Lemma~\ref{lem:selbergeff} can be computed.
For the latter it suffices, for a subring generated by finitely many given coefficients, to compute a homomorphism onto a finite field, and in characteristic zero two such homomorphisms of distinct residue characteristics;
see \cite[Proposition~3.2]{DF}.

The same algorithms apply to the images of finitely generated subgroups of $\SL_2(k)$ in $\PSL_2(\K)$.
Indeed the full inverse image is generated by lifts of the given generators and $-1$, and discreteness is preserved in both directions by the quotient by this finite central subgroup.
For the lifting problem see~\cite{ACMS}.
Subgroups of $\PGL_2(\K)$ are not considered here: an element of $\PGL_2(\K)$ need not be the image of an element of $\SL_2(\K)$, and need not act on $\T_\K$ by a type-preserving automorphism.
\end{remark}

\begin{remark}\label{rem:cost}
Put $N=|X|$ and $m=n+|F|$.
Throughout Algorithm~\ref{alg:main}, $m\le N$.
In characteristic $p>0$ we even have $|F|+\sum_i\dim_{\F_p}P_i\le N$, since transferring a generator preserves this sum and no other move increases it.
Whenever $\cS$ is admissible, it has at most $m$ visible conjugates by the proof of Lemma~\ref{lem:admissible}.
If $n=0$ its alphabet has $2|F|$ letters, at most $p^N$ in characteristic $p>0$.
Otherwise each visible conjugate has order at most $p^{N-m+1}$, so
\[
  |\cA(\cS)|\le 2(m-1)+m(p^{N-m+1}-1)\le p^N,
\]
where the last inequality uses $2^{m-1}\ge 2(m-1)$.
A single primary of rank $N$ already gives $p^N-1$ letters.

Steps~\ref{st:R2} and~\ref{st:R3} need not enumerate these letters.
By Lemma~\ref{lem:elliptic}, a visible conjugate $Q$ contains an element lowering $w$ if and only if for some consecutive vertices $z,\gamma$ of $[o,w]$ the orbit of $\gamma$ under $Q_z$ contains a neighbour preceding $\gamma$ in $<_z$.
This orbit has at most $q$ elements since $Q_z$ fixes the direction towards $\xi(Q)$.
In the proof of Theorems~\ref{thm:A} and~\ref{thm:C}, the index $[G:G_0]$ is the order of the finite image of $G$ computed in the proof of Lemma~\ref{lem:selbergeff}, and $G_0$ is given by at most $[G:G_0](|X|-1)+1$ Schreier generators.
\end{remark}

\section{Central conjugates and examples}\label{sec:complements}

\begin{definition}\label{def:central}
Let $\K$ be a non-Archimedean local field and let $(o,{<})$ be an ordering of $\T_\K$.
\begin{enumerate}[label=\textup{(\alph*)}]
\item For a vertex $r$ of $\T_\K$, we denote by $\bd\Hh(r)$ the set of the ends $\xi$ of $\T_\K$ such that the ray $[o,\xi)$ passes through $r$.
\item Let $a\in\SL_2(\K)$ be hyperbolic.
An end $\xi$ of $\T_\K$ \emph{projects into} $U(a)$ if $\xi\notin\bd\Hh(r_a)\cup\bd\Hh(r_{a\inv})$.
\item Let $\cS=(P_1,\dots,P_n;F)$ be a system in $\SL_2(\K)$ which is reduced with respect to $(o,{<})$.
A visible conjugate $Q\in\cQ(\cS)$ is \emph{central} if the end $\xi(Q)$ projects into $U(a)$ for every $a\in F$.
\end{enumerate}
\end{definition}

By~\eqref{eq:fundint}, an end of $\T_\K$ which is not an end of $\Ax(a)$ projects into $U(a)$ if and only if the projection of this end to $\Ax(a)$ belongs to $U(a)$.

\begin{proposition}\label{prop:central}
Let $\K$ be a non-Archimedean local field, let $(o,{<})$ be an ordering of $\T_\K$, and let $\cS=(P_1,\dots,P_n;F)$ be a system in $\SL_2(\K)$ which is reduced with respect to $(o,{<})$.
\begin{enumerate}[label=\textup{(\alph*)}]
\item For distinct $a,b\in F$, the two ends of $\Ax(b)$ project into $U(a)$.
\item The entry point $c(Q)$ of every visible conjugate $Q\in\cQ(\cS)$ is $\cA(\cS)$-minimal.
If, for every $i\in\{1,\dots,n\}$, $Q_i$ is a visible conjugate in the connected component of $\Gamma(\cS)$ containing $P_i$, then the system $\cS'=(Q_1,\dots,Q_n;F)$ is reduced with respect to $(o,{<})$, and $G(\cS')=G(\cS)$, $\cQ(\cS')=\cQ(\cS)$, $\Gamma(\cS')=\Gamma(\cS)$ and $\cA(\cS')=\cA(\cS)$.
\item Every connected component of $\Gamma(\cS)$ contains exactly one central visible conjugate $Q$, and $c(Q)\lw c(Q')$ for every other visible conjugate $Q'$ in the same connected component.
\end{enumerate}
\end{proposition}

\begin{proof}
The two ends of $\Ax(b)$ belong to $\bd\Hh(r_b)$ and $\bd\Hh(r_{b\inv})$, and the half-trees $\Hh(r_b)$ and $\Hh(r_{b\inv})$ are disjoint from $\Hh(r_a)$ and $\Hh(r_{a\inv})$ by~\ref{A1}.
This proves (a).

If $a\in F^\pm$ lowers $c(Q)$, then $\Bp(Q)\subseteq\Hh(c(Q))\subseteq\Hh(r_a)$.
Lemma~\ref{lem:claims}\ref{cl:one} would put both endpoints of $\ce_a$ in $\Hh(r_a)$.
Elements of $Q$ preserve $\Bp(Q)$, and elements of other visible conjugates cannot lower $c(Q)$ by Lemma~\ref{lem:claims}\ref{cl:two}.
Hence $c(Q)$ is $\cA(\cS)$-minimal.
Conjugation along the edges of $\Gamma(\cS)$ is reversible, so the smallest set of finite unipotent subgroups which contains $Q_1,\dots,Q_n$ and is closed under conjugation across cut edges is again $\cQ(\cS)$.
Hence $\cQ(\cS')=\cQ(\cS)$, $\Gamma(\cS')=\Gamma(\cS)$ and $\cA(\cS')=\cA(\cS)$, and $\cS'$ is admissible with respect to $(o,{<})$.
Since $Q_i=g_{Q_i}P_ig_{Q_i}\inv$ with $g_{Q_i}\in\gen F$, we have $G(\cS')=G(\cS)$, and the minimality of the entry points $c(Q_i)$ gives \ref{R3} for $\cS'$.
This proves (b).

Orient an edge from $Q$ to $Q'=aQa\inv$ when $\xi(Q)\in\bd\Hh(r_a)$, and in the reverse direction otherwise.
This is well defined by Lemma~\ref{lem:hyperbolic}\ref{hyp:pair}.
By~\ref{A1} each vertex has at most one outgoing edge, so each finite tree component has exactly one sink.
If $\xi(Q)\in\bd\Hh(r_a)$, the horoball $\Bp(Q)$ meets $\Hh(r_a)$ along a ray, hence contains $\ce_a$ by Lemma~\ref{lem:claims}\ref{cl:one}.
Thus the sinks are precisely the central visible conjugates.

Along an oriented edge $Q\to Q'$ one has $c(Q')\lw c(Q)$.
Indeed, take a boundary vertex $z_0$ of $\Bp(Q)$ and write $(z_m)_{m\ge0}$ for the ray from $z_0$ to $\xi(Q)$.
By the definition of a horoball, the closed balls of radius $m$ about $z_m$ increase to $\Bp(Q)$, and their images under $a$ increase to $\Bp(Q')$.
For large $m$ their projections of $o$ are therefore $c(Q)$ and $c(Q')$.
The projection of $o$ to a ball of radius $m$ about $z$ is obtained by deleting the last $m$ edges of $[o,z]$, stopping at $o$ if necessary.
This operation preserves the weak shortlex order.
As $az_m\lw z_m$ for large $m$, it gives $c(Q')\lweq c(Q)$, with equality excluded by~\ref{A3}.
Following the oriented edges proves (c).
\end{proof}

By (b) and (c), the primaries may therefore be chosen to be the central visible conjugates.
The next example shows why the other visible conjugates still enter the description of vertex stabilisers.

\begin{example}\label{ex:crossing}
Let $\K=\F_q((t))$, let $p=\chr\K$, let $(o,{<})$ be an ordering of $\T_\K$ with $o=B(0;0)$, and put
\[
  u=\begin{pmatrix}1&1-t^{-1}\\0&1\end{pmatrix},\qquad g=\begin{pmatrix}1+t^3&1\\t^3&1\end{pmatrix},\qquad f=g\,\mathrm{diag}(t^3,t^{-3})\,g\inv .
\]
For $P=\gen u$, every non-identity element fixes the horoball $\Bp(P)=\{B(x;n):x\in\K,\ n\le-1\}$.
The axis of $f$ joins $g(\infty)=1+t^{-3}$ to $g(0)=1$.
Number its vertices so that $x_0=o$ and $fx_i=x_{i+6}$.
On the attracting side $x_i=B(1;i)$ for $i\ge0$.
On the other side the first three vertices are $B(0;-1),B(0;-2),B(0;-3)$, followed by $B(t^{-3};-2)$ and $B(t^{-3};-1)$.
Hence $\Bp(P)$ meets the axis in $[x_{-5},x_{-1}]$.

The roots $(r_f,r_{f\inv})$ are $(x_{-3},x_4)$ if $x_1<_ox_{-1}$, and $(x_{-4},x_3)$ if $x_{-1}<_ox_1$.
Thus $\Bp(P)$ contains $\ce_f$, and $\Bp(Q_1)$, where $Q_1=fPf\inv$, meets the axis in $[x_1,x_5]$ and contains $\ce_{f\inv}$.
The two horoballs lie on opposite sides of $o$, and these are the only visible conjugates.
Their entry points are $x_{-1}$ and $x_1$;
see Figure~\ref{fig:crossing}.
For each horoball its own root is fixed by every element of its group.
For the root on the other side the projection to the horoball is its entry point, which lies off the path from $o$ to that root.
The same test applies to $c(P)=x_{-1}$, which also lies outside both hyperbolic lowering sets.
Lemma~\ref{lem:elliptic} gives \ref{R2} and~\ref{R3}.
Hence the system $(P;f)$ is reduced with respect to $(o,{<})$, and $\gen{u,f}=P*\gen f$ is discrete by Theorem~\ref{thm:criterion}.
The least representatives $x_{-1}$ and $x_1$ have stabilisers $P$ and $Q_1$, respectively, by Theorem~\ref{thm:criterion} and Proposition~\ref{prop:central}(b).
These stabilisers are distinct and conjugate.
Let $\cS'$ be a system in $\SL_2(\K)$ which is reduced with respect to $(o,{<})$ and satisfies $G(\cS')=\gen{u,f}$.
By Theorem~\ref{thm:criterion}\ref{crit:fd} the set $D(\cA(\cS'))$ consists of the least vertices of the orbits of $\gen{u,f}$, so it contains $x_{-1}$ and $x_1$.
Each of the stabilisers $P$ and $Q_1$ is a maximal finite subgroup of $\gen{u,f}$ by the free product normal form, hence a visible conjugate of $\cS'$ by Theorem~\ref{thm:criterion}\ref{crit:stab}, and distinct primaries of $\cS'$ are never conjugate.
Thus at least one of $P$ and $Q_1$ is a visible conjugate of $\cS'$ which is not a primary of $\cS'$.
\end{example}

\begin{example}\label{ex:chain}
Keep the notation of Example~\ref{ex:crossing}, put $f_1=f$ and set
\[
  g_2=\begin{pmatrix}t^2&-1-t^2\\1&-1\end{pmatrix},\qquad f_2=g_2\,\mathrm{diag}(t^3,t^{-3})\,g_2\inv .
\]
Its axis has vertices $y_i=B(1+t^2;i)$ and $y_{-i}=B(t^2;i)$ for $i\ge0$, with $f_2y_j=y_{j+6}$.
In particular $y_0=o$, $y_1=x_1$, and $y_2=x_2$.
Suppose that the ordering $(o,{<})$ satisfies $x_{-1}<_ox_1$ and $y_{-1}<_ox_1$; recall that $x_1=y_1$.
Then the roots of $f_1,f_1\inv,f_2,f_2\inv$ are $x_{-4},x_3,y_{-4},y_3$, respectively, and these four vertices are pairwise incomparable.

The end of $Q_1$ is $f_1(\infty)=1+t^3/(t^6-1)$, so the ray from $x_1$ to this end passes through $x_2$ and $x_3$, while $y_3\ne x_3$.
Consequently $\Bp(Q_1)$ meets the second axis in $[y_1,y_3]$, containing $\ce_{f_2\inv}$.
Put $Q_2=f_2\inv Q_1 f_2$.
Its horoball meets the second axis in $[y_{-5},y_{-3}]$.
The three horoballs of $P,Q_1,Q_2$ have entry points $x_{-1}, x_1,y_{-3}$, respectively, in pairwise disjoint half-trees.
Their contained cut edges are, respectively, $\ce_{f_1}$, the pair $\ce_{f_1\inv},\ce_{f_2\inv}$, and $\ce_{f_2}$.
Thus the visibility graph is the path $P,Q_1,Q_2$, attaining the bound $n+|F|$ from Lemma~\ref{lem:admissible};
see Figure~\ref{fig:chain}.
For each of the three horoballs the four roots and $c(P)$ either belong to it or lie on paths from $o$ avoiding its entry point.
As in Example~\ref{ex:crossing}, this proves that the system $(P;f_1,f_2)$ is reduced with respect to $(o,{<})$.
Hence $\gen{u,f_1,f_2}=P*\gen{f_1}*\gen{f_2}$ is discrete.
\end{example}

\begin{figure}[ht]
\centering
\begin{tikzpicture}[x=0.85cm,y=0.85cm, every node/.style={font=\small}]
  \draw[gray!25,line width=11pt,line cap=round,line join=round] (-5,0) -- (-1,0) (-3,0) -- (-3,1.7);
  \draw[gray!25,line width=11pt,line cap=round,line join=round] (1,0) -- (5,0) (3,0) -- (3,1.7);
  \draw[densely dashed] (-3,0) -- (-3,2.1) node[above] {$\xi(P)=\infty$};
  \draw[densely dashed] (3,0) -- (3,2.1) node[above] {$\xi(Q_1)$};
  \node at (-4.5,0.75) {$\Bp(P)$};
  \node at (4.5,0.75) {$\Bp(Q_1)$};
  \draw (-6.6,0) -- (6.6,0);
  \node[left] at (-6.6,0) {$1+t^{-3}$};
  \node[right] at (6.6,0) {$1$};
  \draw[very thick] (-4,0) -- (-3,0);
  \draw[very thick] (2,0) -- (3,0);
  \foreach \i in {-6,...,6} \fill (\i,0) circle (1.5pt);
  \foreach \i in {-1,1} \filldraw[fill=white] (\i,0) circle (2pt);
  \foreach \i in {-6,...,-1,1,2,...,6} \node[below] at (\i,-0.05) {$x_{\i}$};
  \node[below] at (0,-0.05) {$o$};
  \draw[->] (-0.5,-0.95) -- (0.5,-0.95) node[midway,below] {$f$};
\end{tikzpicture}
\caption{The axis of $f$ in Example~\ref{ex:crossing}, for the order at $o$ in which $x_{-1}$ precedes $x_1$.
The shaded regions indicate the traces of the horoballs $\Bp(P)$ and $\Bp(Q_1)$, where $Q_1=fPf\inv$;
the open circles are their entry points $x_{-1}$ and $x_1$, and the thick edges are the cut edges $\ce_f=\{x_{-4},x_{-3}\}\subseteq\Bp(P)$ and $\ce_{f\inv}=\{x_2,x_3\}\subseteq\Bp(Q_1)$.}\label{fig:crossing}

\bigskip
\begin{tikzpicture}[x=0.85cm,y=0.85cm, every node/.style={font=\small}]
  \coordinate (o) at (0,0);
  \coordinate (x1) at (1,0);
  \coordinate (x2) at (2,0);
  \foreach \i in {1,...,6} {
    \coordinate (xm\i) at ({-0.9*\i},{0.42*\i});
    \coordinate (ym\i) at ({-0.9*\i},{-0.42*\i});
  }
  \foreach \k in {1,...,4} {
    \pgfmathtruncatemacro{\j}{\k+2}
    \coordinate (x\j) at ({2+0.9*\k},{0.42*\k});
    \coordinate (y\j) at ({2+0.9*\k},{-0.42*\k});
  }
  \begin{scope}[gray!25,line width=11pt,line cap=round,line join=round]
    \draw (xm5) -- (xm1) (xm3) -- ++(0.55,1.2);
    \draw (x1) -- (x2) -- (x5) (x2) -- (y3) (x3) -- ++(0,1.3);
    \draw (ym5) -- (ym3) (ym4) -- ++(0.55,-1.2);
  \end{scope}
  \draw[densely dashed] (xm3) -- ++(0.7,1.53) node[above] {$\xi(P)$};
  \draw[densely dashed] (x3) -- ++(0,1.7) node[above] {$\xi(Q_1)$};
  \draw[densely dashed] (ym4) -- ++(0.7,-1.53) node[below] {$\xi(Q_2)$};
  \node at (-5.0,1.35) {$\Bp(P)$};
  \node at (1.7,0.95) {$\Bp(Q_1)$};
  \node at (-5.0,-1.35) {$\Bp(Q_2)$};
  \draw ({-0.9*6.6},{0.42*6.6}) -- (o) -- ({-0.9*6.6},{-0.42*6.6});
  \draw (o) -- (x2);
  \draw ({2+0.9*4.6},{0.42*4.6}) -- (x2) -- ({2+0.9*4.6},{-0.42*4.6});
  \node[left] at ({-0.9*6.6},{0.42*6.6}) {$1+t^{-3}$};
  \node[left] at ({-0.9*6.6},{-0.42*6.6}) {$t^2$};
  \node[right] at ({2+0.9*4.6},{0.42*4.6}) {$1$};
  \node[right] at ({2+0.9*4.6},{-0.42*4.6}) {$1+t^2$};
  \draw[very thick] (xm4) -- (xm3);
  \draw[very thick] (x2) -- (x3);
  \draw[very thick] (ym4) -- (ym3);
  \draw[very thick] (x2) -- (y3);
  \foreach \v in {o,x1,x2} \fill (\v) circle (1.5pt);
  \foreach \i in {1,...,6} {\fill (xm\i) circle (1.5pt); \fill (ym\i) circle (1.5pt);}
  \foreach \j in {3,...,6} {\fill (x\j) circle (1.5pt); \fill (y\j) circle (1.5pt);}
  \foreach \v in {xm1,x1,ym3} \filldraw[fill=white] (\v) circle (2pt);
  \begin{scope}[every node/.style={font=\scriptsize}]
    \node[below=1pt] at (o) {$o$};
    \node[below=1pt] at (x1) {$x_1$};
    \node[below=1pt] at (x2) {$x_2$};
    \foreach \i in {1,3,4,5} \node[below=1pt] at (xm\i) {$x_{-\i}$};
    \foreach \i in {3,4,5} \node[above=1pt] at (ym\i) {$y_{-\i}$};
    \node[below right=-1pt] at (x3) {$x_3$};
    \node[below=1pt] at (y3) {$y_3$};
    \node[above=1pt] at (x5) {$x_5$};
  \end{scope}
  \begin{scope}[shift={(1.2,-3.1)}]
    \node (P) at (0,0) {$P$};
    \node (Q1) at (2.2,0) {$Q_1$};
    \node (Q2) at (4.4,0) {$Q_2$};
    \draw[->] (P) -- node[above] {$f_1$} (Q1);
    \draw[->] (Q1) -- node[above] {$f_2\inv$} (Q2);
    \node[left] at (-0.4,0) {$\Gamma(\cS)$:};
  \end{scope}
\end{tikzpicture}
\caption{The axes of $f_1$ and $f_2$ in Example~\ref{ex:chain}, which share the segment $[o,x_2]=[y_0,y_2]$.
The shaded regions indicate the traces of the horoballs $\Bp(P)$, $\Bp(Q_1)$, and $\Bp(Q_2)$;
the open circles are their entry points $x_{-1}$, $x_1$, and $y_{-3}$, and the thick edges are the cut edges $\ce_{f_1}$, $\ce_{f_1\inv}$, $\ce_{f_2\inv}$, and $\ce_{f_2}$, whose endpoints farther from $o$ are the roots $x_{-4}$, $x_3$, $y_3$, and $y_{-4}$, respectively.
Below, the visibility graph $\Gamma(\cS)$, each edge labelled in the direction of its arrow.}\label{fig:chain}
\end{figure}

\begin{example}\label{ex:run}
Keep the notation and the ordering $(o,{<})$ of Example~\ref{ex:chain}, and put $a_1=uf_1$ and $a_2=f_1f_2$.
We follow a run of Algorithm~\ref{alg:main} on $\K$, $(o,{<})$ and the set $X=\{u,a_1,a_2\}$, which generates the group $\gen{u,f_1,f_2}$ of Example~\ref{ex:chain}.

\emph{First pass.}
Step~\ref{st:tidy} transfers $u$ to the list of primaries, so that $\cS=(P;a_1,a_2)$ with $P=\gen u$.
The element $u$ fixes $x_{-1}$ and $x_{-2}$ and moves $o$.
Hence $[o,a_1o]=(o,x_{-1},uo,ux_1,\dots,ux_6)$, while $[o,a_1\inv o]$ begins with $o,x_{-1},\dots,x_{-7}$.
Moreover $a_1$ maps $[x_{-7},x_{-1}]$ onto $[x_{-1},ux_5]$, and these two segments meet only in $x_{-1}$.
The union of the segments $a_1^m[x_{-7},x_{-1}]$, $m\in\Z$, is therefore a bi-infinite geodesic on which $a_1$ acts as a translation by $6$, so $a_1$ is hyperbolic with $\ell(a_1)=6$ and $|a_1|=8$.
By Lemma~\ref{lem:hyperbolic}, $(r_{a_1},r_{a_1\inv})$ is $(x_{-5},ux_2)$ if $x_{-2}<_{x_{-1}}uo$, and $(x_{-4},ux_3)$ otherwise.
Similarly $[o,a_2o]$ begins with $x_0,x_1,\dots,x_6$, and $[o,a_2\inv o]=(y_0,y_{-1},\dots,y_{-6},f_2\inv x_{-1},\dots,f_2\inv x_{-6})$.
These two geodesics meet only in $o$, so $a_2$ is hyperbolic with $\ell(a_2)=|a_2|=12$, and $(r_{a_2},r_{a_2\inv})=(f_2\inv x_{-1},x_6)$ because $y_{-1}<_ox_1$.
The geodesics from $o$ to the roots of $a_1,a_1\inv,a_2,a_2\inv$ begin with $(o,x_{-1},x_{-2})$, $(o,x_{-1},uo)$, $(o,y_{-1})$ and $(o,x_1)$, respectively.
Hence the four roots are pairwise incomparable, and step~\ref{st:R1} makes no replacement.

In step~\ref{st:adm}, the only cut edge contained in $\Bp(P)$ is $\ce_{a_1}$.
The group $a_1Pa_1\inv=uQ_1u\inv$ has horoball $u\Bp(Q_1)$, which is disjoint from $\Bp(P)$ and contains $\ce_{a_1\inv}$ and no other cut edge.
Algorithm~\ref{alg:admissible} therefore returns $\cQ(\cS)=\{P,uQ_1u\inv\}$, and $\cS$ is admissible with respect to $(o,{<})$.

In step~\ref{st:R2}, the projection of $r_{a_1\inv}$ to $\Fix(u\inv)=\Bp(P)$ is $x_{-1}$, and $u\inv$ maps the neighbour $uo$ of $x_{-1}$ on $[x_{-1},r_{a_1\inv}]$ to $o$, the parent of $x_{-1}$.
By Lemma~\ref{lem:elliptic} the elliptic letter $u\inv$ lowers $r_{a_1\inv}$.
The letter $a_1\inv$ is replaced by $a_1\inv u=f_1\inv$, that is, $a_1$ is replaced by $f_1$, and $\cS=(P;f_1,a_2)$.

\emph{Second pass.}
The roots of $f_1,f_1\inv,a_2,a_2\inv$ are $x_{-4},x_3,f_2\inv x_{-1},x_6$, respectively.
Since $x_3$ lies on $[o,x_6]$, the letter $f_1\inv$ lowers $r_{a_2\inv}$, and no other hyperbolic letter lowers the root of another.
As $r_{f_1\inv}\ne r_{a_2\inv}$, step~\ref{st:R1} replaces $a_2\inv$ by $a_2\inv f_1=f_2\inv$, that is, $a_2$ by $f_2$.

\emph{Third pass.}
The system is now $(P;f_1,f_2)$, which is reduced with respect to $(o,{<})$ by Example~\ref{ex:chain}, and Algorithm~\ref{alg:main} returns it.
The complexity of Definition~\ref{def:Omega} has decreased twice: the displacements of the two hyperbolic generators are $(|a_1|,|a_2|)=(8,12)$, then $(|f_1|,|a_2|)=(6,12)$, and finally $(|f_1|,|f_2|)=(6,6)$.
\end{example}

\begin{remark}\label{rem:scope}
Parts~\ref{crit:fd}--\ref{crit:free} of Theorem~\ref{thm:criterion} hold on any ordered tree $(\T,o,{<})$ for a finite set $F$ of hyperbolic elements of $\Autp(\T)$ with $F\cap F\inv=\emptyset$ and pairwise distinct non-trivial finite subgroups of $\Autp(\T)$ as primaries.
Each non-trivial finite $Q\le\Autp(\T)$ fixes a vertex, so $\Bp(Q)=\bigcup_{1\ne e\in Q}\Fix(e)$ is a $Q$-invariant subtree.
Use the same closure under conjugation when $\ce_a\subseteq\Bp(Q)$ and retain finiteness of $\cQ$, \ref{A1}, \ref{A3}, \ref{A4}, \ref{R2} and~\ref{R3}.
By \ref{A3} each elliptic letter belongs to a unique $Q$, so the same proof applies. Finite vertex stabilisers give discreteness in the topology of pointwise convergence.
For a different approach by foldings of graphs of groups see~\cite{KWM}.
\end{remark}

\appendix

\section{A proof by congruence reduction}\label{sec:direct}

This appendix gives a proof of Theorems~\ref{thm:A} and~\ref{thm:C} which does not use Algorithm~\ref{alg:main}.
It rests on the following criterion for discreteness, stated in terms of the elements of the group alone.
Its proof follows the structure theory of discrete subgroups of $\SL_2(\K)$ (see \cite[Chapter~II, \S1.5]{Serre}, and \cite{CKK} in positive characteristic):
the subtrees of $\T_\K$ fixed by unipotent subgroups are collapsed, and the structure theorem for groups acting on trees \cite[Chapter~I, \S5.4, Theorem~13]{Serre} is applied to the resulting tree.

\begin{theorem}\label{thm:structure}
Let $\K$ be a non-Archimedean local field and let $G$ be a finitely generated subgroup of $\SL_2(\K)$ with unipotent torsion.
Then $G$ is discrete if and only if every elliptic element of $G$ has finite order and no hyperbolic element of $G$ fixes the fixed end of a non-trivial unipotent element of $G$.

In this case there are ends $\xi_1,\dots,\xi_n$ of $\T_\K$ and a free subgroup $F_0$ of $G$ of finite rank acting freely on $V(\T_\K)$ such that $G=P_1*\cdots*P_n*F_0$, where $P_i$ is the stabiliser of $\xi_i$ in $G$ and is a non-trivial finite group of unipotent elements.
Every non-trivial elliptic element of $G$ is conjugate into exactly one $P_i$.
In characteristic zero $n=0$.
\end{theorem}

\begin{proof}[Proof of Theorem~\textup{\ref{thm:structure}}]
By Lemma~\ref{lem:certificate} it suffices to treat the case when $G$ admits neither certificate.
Every non-trivial elliptic element is unipotent of finite order.
For an end $\xi$ put $P_\xi=G\cap U_\xi$.
If $P_\xi\ne1$, the absence of certificates of type~\ref{C2} shows that every element of $G$ fixing $\xi$ is elliptic, so the stabiliser of $\xi$ is $P_\xi$.

For each such $\xi$, let $B_\xi=\bigcup_{1\ne u\in P_\xi}\Fix(u)$.
This is a union of nested subtrees.
The $B_\xi$ are pairwise disjoint by Lemma~\ref{lem:C1}\ref{C1:prod}, and $gB_\xi=B_{g\xi}$.
Collapse each $B_\xi$ to a vertex $b_\xi$.
The resulting graph is a tree on which $G$ acts without inversions, since each surviving edge has a unique preimage edge.
The stabiliser of $b_\xi$ is $P_\xi$.
Every other vertex has trivial stabiliser, and so does each surviving edge, since an edge fixed by $u\ne1$ is contained in $\Fix(u)\subseteq B_{\xi_u}$.

By \cite[Chapter~I, \S5.4, Theorem~13]{Serre}, $G$ is the free product of one $P_\xi$ from each orbit of the $b_\xi$ and a free group $F_0$.
Finite generation of $G$ implies that only finitely many factors occur, that each is finitely generated, and that $F_0$ has finite rank.
Each $P_\xi$ is thus a finitely generated abelian torsion group, hence finite.
All original vertex stabilisers are trivial or contained in a $P_\xi$, so $G$ is discrete by Lemma~\ref{lem:discrete} and the free product normal form shows that $F_0$ meets every conjugate of a finite factor trivially.
Hence $F_0$ acts freely on vertices.
A non-trivial elliptic element belongs to $P_\xi$ for its unique fixed end $\xi$, whose orbit determines the unique factor up to conjugacy.
In characteristic zero no such element exists.
\end{proof}

\begin{remark}\label{rem:structure}
Finite generation is necessary.
In positive characteristic the infinite compact group $U_\infty\cap\SL_2(\OO)$ has unipotent torsion and admits neither certificate.
For $\K=\F_p((t))$ this is the group of \cite[Example~6.1]{CLS}.
In characteristic zero, by contrast, the first assertion of Theorem~\ref{thm:structure} holds for every subgroup of $\SL_2(\K)$ by \cite[Proposition~1.3]{CLS}.
\end{remark}

\begin{proof}[Second proof of Theorems~\textup{\ref{thm:A}} and~\textup{\ref{thm:C}}]
Let $G=\gen X$ and compute a normal subgroup $G_0$ of finite index of $G$ with unipotent torsion as in Lemma~\ref{lem:selbergeff}.
Run the following two searches in parallel.

First enumerate words and pairs of words in the generators of $G_0$ and test for \ref{C1} and~\ref{C2}.
Ellipticity is detected by the valuation of the trace, \ref{C1} by Lemma~\ref{lem:C1}\ref{C1:rec}, and $h\xi_u=\xi_u$ by the equality of the eigenlines of $u$ and $huh\inv$.
By Theorem~\ref{thm:structure} this search succeeds exactly when $G_0$ is indiscrete.

Second, enumerate the non-Archimedean places $\qq$ of $k$ at which the entries of the generators of $G_0$ are integral.
For each $\qq$ compute Schreier generators of the kernel $N_\qq$ of the reduction homomorphism at $\qq$ on $G_0$ and test whether $N_\qq$ acts freely on vertices, using \cite[Theorem~A]{Markowitz} and the effective tree operations of Lemma~\ref{lem:global}.
The action of $G_0$ is faithful.
A positive test proves discreteness, since $N_\qq$ has finite index in $G$.
Conversely, suppose $G_0$ is discrete and take the finite factors $P_i$ of Theorem~\ref{thm:structure}.
At all but finitely many $\qq$, every non-identity matrix in $\bigcup_iP_i$ remains non-identity after reduction.
Every non-trivial elliptic element of $G_0$ is conjugate into one of the $P_i$.
Normality of $N_\qq$ in $G_0$ therefore gives a free action of $N_\qq$ on vertices at every such $\qq$.
This proves Theorem~\ref{thm:A}.

In the discrete case the second search also gives a right transversal of $N_\qq$ in $G$ by composing the two Schreier transversals.
Test $gt\inv$ for each transversal element $t$ by \cite[Theorem~C]{Markowitz}.
When the tree action of $gt\inv$ is represented by a word in the generators of $N_\qq$, evaluate the word in $\SL_2(k)$ and compare it with $gt\inv$:
the kernel of the ambient tree action is $\{\pm1\}$.
Faithfulness on $N_\qq$ gives at most one candidate matrix.
A successful comparison, followed by multiplication by $t$, expresses $g$ as a word in the elements of $X\cup X\inv$.
If every comparison fails, then $g\notin G$.
\end{proof}

\begin{remark}\label{rem:schreier}
Both proofs of Theorems~\ref{thm:A} and~\ref{thm:C} compute Schreier generators of the subgroup $G_0$ of Lemma~\ref{lem:selbergeff}, at the one or two places chosen in the proof of that lemma.
The proof above computes in addition Schreier generators of the kernels $N_\qq$ for an enumeration of places $\qq$, and the place at which the second search succeeds is not known in advance.
If $G_0$ is discrete and $N_\qq$ acts freely on vertices, then $N_\qq$ contains no non-trivial unipotent element, so reduction at $\qq$ is injective on each finite factor $P_i$ of Theorem~\ref{thm:structure} and $[G_0:N_\qq]\ge |P_i|$ for every $i$.
If $G_0$ is generated by $r$ elements, the Schreier bound gives at most $[G_0:N_\qq](r-1)+1$ generators of $N_\qq$ for each application of the algorithm of~\cite{Markowitz}.
Algorithm~\ref{alg:main} is applied to the $r$ generators of $G_0$ themselves, and the number of primaries plus the number of hyperbolic generators never exceeds $r$ (Remark~\ref{rem:cost}).
If $\gen{X}$ has unipotent torsion, Algorithm~\ref{alg:main} applies to $X$ directly.
\end{remark}

\section*{AI usage disclosure}

The authors used GPT-6.3 Astra (OpenAI) and Claude Fable 5.2 (Anthropic) to check proofs for errors, propose arguments for individual steps of proofs, and edit the text. The algorithms, the main results, and the structure of their proofs are due to the authors. The authors have verified every argument and passage produced or modified with these tools, and take full responsibility for the content of the paper.

\end{document}